\documentclass[11pt,reqno]{amsart}

\usepackage{amsmath, amscd, amssymb, amsthm,amsfonts}
\usepackage{euscript, mathrsfs, latexsym,mathabx,stmaryrd}
\usepackage{color}

\usepackage{lmodern}
\usepackage[T1]{fontenc} 

\usepackage{multicol}

\ifx\pdfoutput\undefined
\usepackage{graphicx}
\else
\fi

\ifx\xetex
\usepackage{fontspec}
\usefont{EU1}{lmr}{m}{n}
\else
\fi

\usepackage{url} 
\usepackage{tikz}
\usetikzlibrary{matrix,arrows,positioning}
\tikzset{node distance=2cm, auto}

\usepackage[nodayofweek]{datetime}

\parskip=\medskipamount

\newcommand{\conj}[1]{\quad\textnormal{ #1 }\quad}
\newcommand{\conjj}[1]{\ \textnormal{ #1 }\ }

\newcommand{\normaltext}[1]{\textnormal{#1}}

\makeatletter
\def\imod#1{\allowbreak\mkern2.5mu({\operator@font mod}\,#1)}
\makeatother

\newcommand{\e}{\epsilon}

\newcommand{\s}{\sigma}

\newcommand{\ga}{\gamma}

\renewcommand{\d}{\delta}

\usepackage{bbm}

\newcommand{\CC}{\mathbb{C}}

\newcommand{\FF}{\mathbb{F}}

\newcommand{\QQ}{\mathbb{Q}}
\newcommand{\RR}{\mathbb{R}}

\newcommand{\ZZ}{\mathbb{Z}}

\newcommand{\kk}{\mathbb{k}}

\theoremstyle{plain}

\newtheorem{thm}{Theorem}[section]
\newtheorem*{introthm}{Theorem}

\newtheorem{prop}[thm]{Proposition}

\newtheorem{lemma}[thm]{Lemma}

\theoremstyle{remark}

\theoremstyle{definition}

\newtheorem{example}[thm]{Example}

\newtheorem{defn}[thm]{Definition}

\newtheorem{remark}[thm]{Remark}

\numberwithin{equation}{section}

\usepackage[shortlabels]{enumitem}
\usetikzlibrary{knots}
\usetikzlibrary{calc}
\usetikzlibrary{arrows}
\usepackage{booktabs,array}
\usepackage[colorlinks,linkcolor=blue,citecolor=blue]{hyperref}

\usepackage{overpic}
\usepackage{mathtools}
\usepackage{float}

\begin{document}

\title[Non-orientable surfaces and plane curve singularities]{Non-orientable surfaces bounded by links of plane curve singularities}
\date{\today}
\author[Cooper]{Benjamin Cooper}
\address{University of Iowa, Department of Mathematics, 14 MacLean Hall, Iowa City, IA 52242-1419 USA}

\def\BC#1{\textcolor[rgb]{0,.5,1}{ [BC: #1]}}
\def\OLD#1{\textcolor[rgb]{1,.69,.4}{ [OLD STUFF: #1]}}
\def\OPT#1{\textcolor[rgb]{1,.61,0}{ [OPTIONAL: #1]}}

\newcommand{\tm}{\widetilde{m}}
\newcommand{\Om}{\Omega}
\newcommand{\pa}{\partial}
\newcommand{\z}{z}
\newcommand{\T}{T}
\renewcommand{\d}{\delta}
\newcommand{\h}{h}
\renewcommand{\t}{t}
\newcommand{\G}{\Gamma}
\newcommand{\A}{\Lambda}
\renewcommand{\kk}{k}
\newcommand{\lab}[1]{\normaltext{#1}}
\newcommand{\nt}[1]{\normaltext{#1}}
\newcommand{\vnp}[1]{\lvert #1 \rvert}
\newcommand{\I}{[0,1]}
\newcommand{\xto}[1]{\xrightarrow{#1}}
\newcommand{\xfrom}[1]{\xleftarrow{#1}}
\newcommand{\from}{\leftarrow}
\newcommand{\op}{\normaltext{op}}
\newcommand{\Hom}{Hom}
\newcommand{\coker}[0]{\operatorname{coker}}
\newcommand{\im}[0]{\operatorname{im}}

\newcommand{\Kh}{Kh}                         
\newcommand{\Khr}{\widetilde{Kh}}            
\newcommand{\lk}{\operatorname{lk}}          
\newcommand{\CP}{\CC P^2}
\newcommand{\CPb}{\overline{\CC P}{}^2}
\newcommand{\LX}{L_X}                         
\newcommand{\NX}{N_X}                         
\newcommand{\tN}{\widetilde N}
\newcommand{\tB}{\widetilde B}
\newcommand{\te}{\tilde e}
\newcommand{\tPhi}{\widetilde\Phi}
\newcommand{\floor}[1]{\lfloor #1 \rfloor}   
\newcommand{\kbr}[1]{[\![#1]\!]}             
\newcommand{\gl}{\mathfrak{gl}}

\tikzset{
  ex/.style={line width=0.9pt,black},
  st/.style={line width=1.1pt,blue!70!black},
  lab/.style={font=\footnotesize,inner sep=1.5pt},
  tlab/.style={font=\scriptsize,inner sep=1pt},
  dot/.style={circle,fill=black,inner sep=1.2pt},
  rdot/.style={circle,fill=red!75!black,inner sep=1.5pt},
  gdot/.style={circle,fill=green!45!black,inner sep=1.5pt},
  bdot/.style={circle,fill=blue!70!black,inner sep=1.5pt},
}

\begin{abstract}
If $X$ is a reduced plane curve singularity with $r$ branches and link $\LX$ then the maximum of $\Phi(F) = -e(F)/2 - b_1(F) + \Lambda + r - 1$ when taken over all connected, smooth, properly embedded compact surfaces $F$ in the four-ball with boundary $\LX$ is equal to the sum $S(X) = \sum_P \floor{m_P^2/2}$ where $m_P$ are multiplicities of the infinitely near points of $X$. The maximum is attained by a surface $\NX$ which is constructed using the description of $\LX$ as an iterated cable. When $X$ has one branch, $S(X)$ is equal to the invariant $t(\LX)$ of Ballinger, and the corresponding class gives a label for singular points in the skein lasagna modules whenever certain Khovanov homology groups are one-dimensional.
\end{abstract}

\maketitle

\section{Introduction}\label{introsec}

While studying the relationship between the geometry of a plane curve singularity $X\subset \CC^2$ and the topology of its link $\LX = S^3_\epsilon\cap X$, Milnor asked whether the smallest number of crossing changes which turn $\LX$ into an unlink is equal to the number $\d(X)$ of double points which are concentrated at the singularity \cite[Rem. 10.9]{Mil}. For the torus knot $T(p,q)$, corresponding to $X=\{(x,y) : y^p=x^q\}$, this is the question of whether the unknotting number is $(p-1)(q-1)/2$. The first answer came from P. Kronheimer and T. Mrowka  \cite{KM} who used gauge theory to show that, when $\LX$ is a knot, a smooth oriented surface $F$ in the four-ball $B^4$ with boundary $\partial F=\LX$ has genus at least $\d(X)$. Later, J. Rasmussen gave a combinatorial proof for torus knots \cite{Ras} using the Lee deformation of Khovanov homology \cite{Kh,Lee}.

The purpose of this paper is to show that a non-orientable statement of Milnor type holds for the link $\LX$ of every plane curve singularity $X$. This result is best understood as a continuation of a history of partial results for surfaces which are not required to be orientable. Recall that a connected compact surface $F\subset B^4$ with boundary a link $L$ has two basic invariants: its first Betti number $b_1(F)$ and its normal Euler number $e(F)$, see Def. \ref{eulerdef}. When $L$ is a knot $K$, C. Gordon and R. Litherland showed that $\vnp{\s(K) - e(F)/2} \leq b_1(F)$, where $\s(K)$ is the signature \cite{GL}. P. Ozsv\'{a}th, A. Stipsicz and Z. Szab\'{o} proved an inequality of the same shape, $\vnp{\upsilon(K) - e(F)/4} \leq b_1(F)/2$, using an invariant $\upsilon(K)$ which they extracted from knot Floer homology \cite[Thm. 1.1]{OSS}. J. Batson used the Heegaard-Floer $d$-invariant to show that the minimum $\ga_4(K)$ of $b_1(F)$ over all non-orientable surfaces $F$ can be arbitrarily large \cite{Bat}. For each torus knot $T(p,q)$, Batson defined a surface $F_{p,q}$ which is obtained from a sequence of non-orientable band moves, sometimes called {\em pinches}, and conjectured that $b_1(F_{p,q}) = \ga_4(T(p,q))$. S. Jabuka and C. Van Cott studied this conjecture as a non-orientable analogue of the Milnor conjecture \cite{JVC}. A. Lobb showed that the conjecture is false: the knot $T(4,9)$ bounds a M\"{o}bius band, while $b_1(F_{4,9}) = 2$ \cite{Lobb}. J. Sabloff observed that the two surfaces bounded by $T(4,9)$ have different normal Euler numbers and proved that $F_{p,q}$ has the smallest first Betti number among the surfaces with boundary $T(p,q)$ which have the same normal Euler number as $F_{p,q}$ \cite[Thm. 1.1]{Sab}. Unlike Batson's conjecture, the statement of our result below combines the invariants $e(F)$ and $b_1(F)$.

Suppose that $X$ is a reduced plane curve germ with $r$ branches and that $\LX = K_1\cup\cdots\cup K_r$ is its link, with the orientation of each component induced by the complex structure of the corresponding branch. The singularity $X$ is resolved by blowing up a finite sequence of points, the {\em infinitely near points} $P$ of $X$, and the strict transform of $X$ has a multiplicity $m_P$ at each of them \cite[\S 3.5]{Wall}. Our upper bound is the invariant
$$S(X) := \sum_P \floor{m_P^2/2}.$$
Informally, the number $S(X)$ is analogous to the number of double points $\d(X)= \sum_P m_P(m_P-1)/2$ \cite[Thm. 6.5.9]{Wall}, because it can be obtained by replacing each $m_P(m_P-1)/2$ summand with $\floor{m_P^2/2}$. When $X$ has one branch, $\d(X)$ is also the genus of the Milnor fiber.
If $F\subset B^4$ is a connected compact, orientable or non-orientable, surface with boundary $\LX$ then set
$$\Phi(F) := -\frac{1}{2} e(F) + \Lambda - b_1(F) + r - 1\conj{ where } \Lambda := \sum_{i<j} \lk(K_i, K_j).$$
Notice that when $r=1$, the quantity $-e(F)/2 - b_1(F)$ appears above. Our main result is stated below; the precise conventions will be discussed at the beginning of \S\ref{boundsec}.

\begin{introthm}
If $X$ is a reduced plane curve germ with $r$ branches then every connected compact surface $F\subset B^4$ with $\pa F = \LX$ satisfies
$$\Phi(F) \leq S(X) \conj{ and } \Phi(F) \textnormal{ is even.}$$
Moreover, there is a connected compact surface $\NX\subset B^4$ with $\pa\NX = \LX$ for which the inequality is sharp: $\Phi(\NX) = S(X)$.
\end{introthm}

For example, the cusp $y^2 = x^3$ has $S(X) = 2$ and the surface $\NX$ is a M\"{o}bius band with $e = -6$ which is bounded by the right-handed trefoil. The node $xy = 0$ has $S(X) = 2$ and $\NX$ is an annulus bounded by the Hopf link with $e = -2$. The annulus $\{xy = \epsilon\}\cap B^4$, which carries the complex orientation, has $e = +2$ and $\Phi = 0$. For the torus knot $T(4,9)$ we have $S(X) = 16$, and both Batson's surface $F_{4,9}$, with $(e, b_1) = (-36, 2)$, and Lobb's M\"{o}bius band, with $(e,b_1) = (-34,1)$, attain the maximum \cite[Rem. 5.4]{Sab}.

The proof has two parts. First in \S \ref{boundsec}, the inequality is obtained by gluing $F$ to the strict transform of the curve inside a blow-up of the ball. The result is a closed non-orientable surface in a closed definite four-manifold, and a theorem of A. Levine, D. Ruberman and S. Strle bounds its normal Euler number \cite[Thm. 10.1]{LRS}. Second in \S\ref{constrsec}, a surface $\NX$ which satisfies $\Phi(\NX)=S(X)$ is constructed using the description of $\LX$ as an iterated cable. Each cabling contributes a cobordism in a solid torus, and a cabling formula for $\Phi$ (Prop. \ref{cabadditive}) shows that the contributions add up to $S(X)$.

Our interest in the number $S(X)$ stems from the problem of extending earlier work by the author with J. S. Carter, M. Khovanov and V. Krushkal \cite{CCKK} from double points to other singularities. In \cite{CCKK} it is shown that an oriented surface in $\RR^4$ with double points induces a map between Khovanov homology groups. This is accomplished by assigning to each double point a generator of the Khovanov homology of the Hopf link, which is the link of the node singularity $xy=0$. For a general singularity $X$ one must choose a class in the Khovanov homology of $\LX$, and the number $S(X)$ indicates where to look. In \S\ref{khsec} we explain how the results of W. Ballinger \cite{Bal} imply that, when $X$ has one branch, the reduced Khovanov homology of $\LX$ with coefficients in any field is nonzero in $(h,q)$-degree $(S(X), 3S(X))$, and we single out a class in a subquotient of this group. Following Ren's idea \cite[\S 3.2 (3)]{CCKK}, we explain in \S\ref{khclasssec} that, when certain Khovanov homology groups are one-dimensional, this class gives a label for singular points in the skein lasagna modules. This will be discussed further in a different paper.

\subsection*{Related work}
There are several related results in the literature. When $X$ has one branch, the link $\LX$ is a knot and our inequality can be deduced from \cite{OSS}, whose inequality can be written as  $-e(F)/2 - b_1(F) \leq -2\upsilon(\LX)$,  together with $-2\upsilon(\LX) = S(X)$, which is implied by M. Tange \cite{Tan} \cite[Lem. 3.5]{BT} (or for torus knots P. Feller and D. Krcatovich \cite[Props. 2.1 \& 2.2]{FK}). For torus knots, Batson's surface $F_{p,q}$ attains this value \cite[Cor. 3.4]{Sab} \cite{JVC}. A Khovanov analogue of the \cite{OSS} inequality for knots is \cite[Thm. 1.1]{Bal}. K. Sato defined unoriented slice-torus invariants by an inequality of this form \cite{Sato}. For links, A. Cavallo proved an inequality of the same form in terms of the $\upsilon$-set of \cite{OSS}, which in our notation is $\Phi(F)\leq -2\upsilon_{\max}(\LX)$ \cite[Prop. 5.13]{Cav}. We do not know of a relationship between $\upsilon_{\max}(\LX)$ and $S(X)$ when $X$ has several branches.

{\bf Organization.}
\S\ref{boundsec} fixes conventions and proves the inequality $\Phi(F)\leq S(X)$ and that $\Phi(F)$ is even.
\S\ref{constrsec} constructs the surface $\NX$ from the cablings of $\LX$ and checks that $\Phi(\NX) = S(X)$.
\S\ref{khsec} relates $S(X)$ to the invariant of Ballinger when $X$ has one branch, and uses the corresponding class to label singular points in the skein lasagna construction.

{\bf Acknowledgments.} The author would like to thank J. S. Carter, M. Khovanov and V. Krushkal \cite{CCKK}. 

This paper was written with assistance from AI tools. Large portions have been rewritten and simplified by the author.

\subsection*{Notation}
Unless indicated otherwise, surfaces are smooth, compact and properly embedded, and are not assumed to be orientable or connected. Homology groups have integer coefficients. Knots and links are oriented and lie in $S^3$.

\section{The bound}\label{boundsec}

This section begins by reviewing some conventions and nomenclature, refining the introduction. In the second half, we prove the inequality $\Phi(F)\leq S(X)$ and the parity of $\Phi(F)$. The proof glues $F$ to the strict transform of the curve in a blow-up of the $4$-ball and applies a theorem of A. Levine, D. Ruberman and S. Strle on non-orientable surfaces in positive definite $4$-manifolds \cite{LRS}. The case of orientable $F$ is reduced to the non-orientable case. Orientable surfaces are also treated directly in Prop. \ref{boundorientprop}.

Let $X$ be a reduced plane curve germ at $0\in\CC^2$ with branches $X_1,\dots,X_r$, and let $B^4\subset\CC^2$ be a Milnor ball for $X$: a closed ball of small radius centered at $0$ whose boundary is transverse to $X$ \cite[Cor. 2.9]{Mil} and such that the pair $(B^4, X\cap B^4)$ is homeomorphic to the cone on the pair $(\partial B^4, X\cap \partial B^4)$ \cite[Thm. 2.10]{Mil}. We will assume $B^4$ to be so small that every smaller concentric sphere is also transverse to $X$. $B^4$ inherits a canonical orientation from $\mathbb{C}^2$ and $S^3=\partial B^4$ is oriented as the boundary of $B^4$. The {\em link} of $X$ is 
$$\LX := X\cap S^3 = K_1\cup\dots\cup K_r \conj{ where } K_i := X_i\cap S^3.$$
Each component $K_i$ is oriented as the boundary of the complex curve $X_i\cap B^4$, which is smooth away from the origin. So the orientation of $\LX$ is determined by the complex structure of $X$, while the orientation of $S^3$ is used for linking numbers, for framings and for the sign of the normal Euler number below. Again, we write $\A := \sum_{i<j}\lk(K_i,K_j)$ for the total linking number.

Let $F\subset B^4$ be a compact, smooth, properly embedded surface, possibly non-orientable, with $\partial F=\LX$. The {\em Seifert framing} of a knot is its push-off along a Seifert surface.

\begin{defn}\label{eulerdef}
The {\em normal Euler number} $e(F)\in\ZZ$ is the signed count of the intersection points of $F$ with a transverse push-off of $F$ which agrees, along each component $K_i$ of $\partial F$, with the push-off given by the Seifert framing of $K_i$.
\end{defn}

The signs in this count do not depend on an orientation of $F$, see \S\ref{constrEulersec}, where relative Euler numbers are discussed further. If $F$ is connected then, as in \S\ref{introsec}, set
\begin{equation}\label{phieq}
\Phi(F) := -\frac{e(F)}{2}+\A-b_1(F)+r-1.
\end{equation}

The classical material on plane curve singularities used below is in \cite[Ch. 3]{Wall}. Blow up the origin and then, repeatedly, points of the exceptional curves through which the strict transform of $X$ passes, until the strict transforms of all branches are smooth and pairwise disjoint and every point at which the strict transform has multiplicity at least $2$ has been blown up \cite[Thm. 3.4.4]{Wall}. The centers $P$ of these blow-ups, the origin included, form a finite list of {\em infinitely near points} of $X$ \cite[\S 3.5]{Wall}.

\begin{defn}\label{Sdef}
If $m_{P,i}$ is the multiplicity at $P$ of the strict transform of the branch $X_i$ and $m_P := \sum_i m_{P,i}$, then $S(X) := \sum_P \floor{m_P^2/2}$.
\end{defn}

Blow-ups at further points with $m_P\le 1$ add $0$ to $S(X)$, so $S(X)$ does not depend on the length of the list. In addition to $S(X)$ and $\A$ we use the two numbers
\begin{equation}\label{oMeq}
o := \#\{P : m_P \textnormal{ odd}\} \conj{ and } M := \sum_P\sum_i m_{P,i}^2.
\end{equation}

The lemma below is used several times in this section and the next.

\begin{lemma}\label{pairinglem}
Let $Z$ be a compact oriented $4$-manifold with $\pa Z = S^3$. If $A,B\subset Z$ are oriented, properly embedded surfaces with disjoint boundaries which meet transversally then
$$A\cdot B = [A]\cdot[B] + \lk(\pa A,\pa B).$$
Here $A\cdot B$ is the signed count of the points of $A\cap B$, and $[A]\cdot[B]$ is the intersection form of the classes $[A],[B]\in H_2(Z,\pa Z) = H_2(Z)$.
\end{lemma}
\begin{proof}
We may assume that $A$ and $B$ are products in a collar of $\pa Z$. Let $A_0$ be a Seifert surface of $\pa A$ in $S^3$ with its interior pushed into the collar. The number $A_0\cdot B$ is computed in the collar and it is equal to $\lk(\pa A,\pa B)$ \cite[Lem. 5.2.3]{Wall}. The union of $A$ and $A_0$ with its orientation reversed is a closed cycle which represents the class $[A]$, so its intersection number with $B$ is $[A]\cdot[B]$. This number is also $A\cdot B - A_0\cdot B$.
\end{proof}

If $B$ is the Seifert push-off of $A$, the lemma reads $e(A) = [A]^2 + 2\A(\pa A)$, where $\A(\pa A)$ is the total linking number of the components of $\pa A$ with its boundary orientation.

The next theorem is our input from Heegaard-Floer theory. 

\begin{thm}{(\cite[Thm. 10.1]{LRS})}\label{lrsthm}
Let $W$ be a closed, smooth, oriented $4$-manifold which is positive definite in its given orientation and satisfies $H_1(W;\ZZ) = 0$. Let $\Sigma\subset W$ be a smooth, closed, connected, non-orientable surface of non-orientable genus $h = 2-\chi(\Sigma)$, so that $\Sigma\cong \#^h\RR P^2$. Let $e$ be the normal Euler number of $\Sigma$ and let $\ell$ be the minimal square of an integral lift of $[\Sigma]\in H_2(W;\ZZ/2)$. Then
$$e \equiv \ell - 2h \pmod 4 \conj{ and } e\geq \ell - 2h.$$
\end{thm}

The theorem below is the first half of the main theorem from \S\ref{introsec}. All of the terms appearing in these equations are discussed in this section above.

\begin{thm}\label{boundthm}
For every connected $F$ as above,
$$\Phi(F)\leq S(X) \conj{ and } e(F) + 2(b_1(F) - r + 1)\equiv o - M \equiv 2\A \pmod 4.$$
\end{thm}

The idea is to pair $F$ with the strict transform $\tilde{D}$ of $X$ in a blow-up of $B^4$ with reversed orientation. This gives a closed non-orientable surface $\Sigma=F\cup_{L_X} \tilde{D}$ in $\#^k\CP$. The inequality is derived from Thm. \ref{lrsthm} by computing the terms $e$, $\ell$ and $h$ from $F$ and the multiplicities $m_{P,i}$.

\begin{proof}
{\em Step 1 (blow up).} Blow up the origin and then the infinitely near points, as many as needed until every point with $m_P\geq 2$ and every point lying on two branches has been blown up. Let $k$ be the number of points blown up and write $\pi : T\to \CC^2$ for this resolution. Then $Z := \pi^{-1}(B^4) \cong B^4\#k\CPb$ \cite[Lem. 8.1.1]{Wall} and $\pa Z \cong S^3$ because $\pi$ restricts to an isomorphism $T\setminus\pi^{-1}(\{0\})\to \CC^2\setminus\{0\}$. The strict transform $\tilde D = \tilde D_1\sqcup\cdots\sqcup\tilde D_r$ is a disjoint union of smooth disks $\tilde D_i := \operatorname{cl}(\pi^{-1}(X_i\cap B^4\setminus \{0\})) \subset Z$ with $\pa\tilde D_i = K_i$ \cite[Thm. 3.3.1]{Wall}.

Let $e_P = [E_P^*]$ be the classes of the total transforms of the exceptional curves. Under $Z\cong B^4\#k\CPb$, these are the classes of the lines in the $k\CPb$-summands, so $e_P\cdot e_Q = -\delta_{PQ}$, and they form a basis of $H_2(Z)$ \cite[Cor. 8.1.4]{Wall}.
 The class of each branch $X_i\cap B^4$ is zero in $H_2(B^4,S^3)$, so the class of its total transform is zero in $H_2(Z,\pa Z) = H_2(Z)$. Since this total transform class is $[\tilde D_i] + \sum_P m_{P,i}\, e_P$ \cite[Lem. 8.2.1]{Wall},
$$[\tilde D_i] = -\sum_P m_{P,i}\, e_P.$$
One can check that $\tilde D_i\cdot E_P^* = m_{P,i}\geq 0$. By Lem. \ref{pairinglem}, the self-intersection of $\tilde D_i$ relative to the Seifert framing of $K_i$ is $e_Z(\tilde D_i) = [\tilde D_i]^2$, so 
$$e_Z(\tilde D_i) = -\sum_P m_{P,i}^2.$$
Notice that blowing up one further point of $\tilde D_i$, which has multiplicity $1$, adds $1$ to $M$ and $1$ to $o$ (see Eqn. \eqref{oMeq}), and blowing up a point off the curve adds nothing to either. So the number $o - M$ and the inequalities proved below do not depend on $k$, and we may assume that $o\geq 1$. This keeps us in the case $\ell>0$ of Thm. \ref{lrsthm}.

{\em Step 2 (orientable $F$).} Thm. \ref{lrsthm} applies to non-orientable surfaces, so if $F$ is orientable then we add a crosscap. In more detail, let $\RR P^2_{-2}\subset S^4$ be the union of a M\"{o}bius band in the equator $S^3$ whose boundary is an unknot with one positive half twist, with its interior pushed into the northern hemisphere, and a disk in the southern hemisphere bounded by the same unknot. The M\"{o}bius band has $e=-2$ relative to the Seifert framing and the disk has $e=0$, so $e(\RR P^2_{-2})=-2$ by Lem. \ref{constrElem}(E1). Replace $F$ by the connected sum $F\#\RR P^2_{-2}$, formed in a small ball in $B^4$ disjoint from $F$. This adds $-2$ to $e$ and $1$ to $b_1$, so $\Phi$ and $e + 2b_1$ are unchanged. The surface $\Sigma$ of Step 3 is orientable exactly when $F$ is, because the disks can always be oriented to match $F$. So from now on $F$ is non-orientable.

{\em Step 3 (close up).} Set $W := B^4\cup_{S^3}(-Z)$. The gluing is by the identity map and respects orientations because $\pa(-Z) = -S^3$, and since $-Z = (-B^4)\#k\CP$ we have $W\cong S^4\#k\CP$. So $W$ is positive definite with $H_1(W) = 0$, and $e_P^2 = +1$. The ball $B^4$ keeps its orientation, so $F$ keeps its Euler number, and $\LX$ is glued to $\LX$, not to its mirror. Near $S^3$, both $F$ and $\tilde D$ may be taken to be products with $\LX$ (for $\tilde D$ by the conic structure \cite[Thm. 2.10]{Mil}, since every blow-up is centered over $0$), so $\Sigma := F\cup_{\LX}\tilde D$ is a smooth, closed, connected, non-orientable surface. The Seifert framings of the $K_i$ give a common framing on both sides of the seam, which we use in Step 4.

{\em Step 4 (genus and Euler number).} Since $\chi(\Sigma) = \chi(F) + r$ and $\chi(F) = 1 - b_1(F)$, we have $h = 2-\chi(\Sigma) = b_1(F) - r + 1$. By Lem. \ref{constrElem}(E1), with the Seifert framings of Step 3 on the seam, the Euler number of $\Sigma$ is the sum of the Euler numbers of $F$ and of the disks $\tilde D_i$, each computed relative to the Seifert framings. The disks are disjoint, so their push-offs meet nothing else. Reversing the orientation of $Z$ changes the sign of every local intersection number. Therefore
$$e_W(\Sigma) = e(F) + \sum_i\big(-e_Z(\tilde D_i)\big) = e(F) + M$$
(for $M$ see Eqn. \eqref{oMeq}). Cross terms between different components of $\pa F$ are already counted in $e(F)$. The term $2\A$ does not appear here, it enters in Step 6.

{\em Step 5 (the number $\ell$).} Each $e_P$ is supported in $-Z$, so $[\Sigma]\cdot e_P\equiv \tilde D\cdot e_P\equiv m_P \pmod 2$. So $[\Sigma]\equiv\sum_P m_P e_P\pmod 2$. An integral lift of $[\Sigma]$ has the form $\sum_P c_Pe_P$ with $c_P\equiv m_P\pmod 2$, and its square in the form $+I_k$ is $\sum_P c_P^2$, which is smallest when $c_P\in\{0,\pm1\}$. So $\ell = \#\{P : m_P \textnormal{ odd}\} = o$.

{\em Step 6 (conclusion).} Since $\tilde D_i\cap\tilde D_j = \emptyset$, Lem. \ref{pairinglem} and Step 1 give $-\lk(K_i,K_j) = [\tilde D_i]\cdot[\tilde D_j] = -\sum_P m_{P,i}m_{P,j}$. Hence
\begin{equation}\label{boundnoethereq}
\lk(K_i,K_j) = \sum_P m_{P,i}m_{P,j} \conj{and} \sum_P m_P^2 = \sum_P\Big(\sum_i m_{P,i}^2 + 2\sum_{i<j} m_{P,i}m_{P,j}\Big) = M + 2\A.
\end{equation}
The first equation is Noether's formula \cite[Lem. 5.2.3]{Wall}.
Thm. \ref{lrsthm} gives $e_W(\Sigma)\geq\ell-2h$. Since $e_W(\Sigma)=e(F)+M$ by Step 4 and $\ell=o$ by Step 5, we have $e(F) + M\geq o - 2h$, so, using $m_P^2\equiv m_P\pmod 2$,
$$-\frac{e(F)}{2} + \A - h \leq \frac{1}{2}\Big(\sum_P m_P^2 - o\Big) = \sum_P\floor{m_P^2/2} = S(X).$$
This proves the inequality.

For the congruences, write 
$2(S(X)-\Phi(F)) = e(F) + M - o + 2h$, and Thm. \ref{lrsthm} says that the right side is non-negative and divisible by $4$. The congruence $e(F) + M\equiv o - 2h\pmod 4$ is the mod $4$ part of Thm. \ref{lrsthm}, and it is the first congruence of the theorem. For the second, an odd square is $1$ and an even square is $0$ modulo $4$, so $\sum_P m_P^2\equiv o\pmod 4$, and Eqn. \eqref{boundnoethereq} gives $o - M\equiv 2\A\pmod 4$.
\end{proof}

Notice that the proof of Thm. \ref{boundthm} uses the fact that $\LX$ is the link of a complex curve only through the existence of the disjoint disks $\tilde D_i$ with the classes of Step 1.

The congruence of Thm. \ref{boundthm} is equivalent to the statement that $\Phi(F)$ is even, because it can be written as $(e(F) - 2\A)/2 + (b_1(F) - r + 1)\equiv 0\pmod 2$. Here $e(F)$ is even, by Lem. \ref{pairinglem} read mod $2$ (with $\ZZ/2$ coefficients the lemma and its proof hold for non-orientable surfaces): the Seifert framings contribute $0$ and each pair of components contributes $\lk(K_i,K_j)$ twice. For knots this is the classical congruence $e\equiv 2b_1\pmod 4$. The number $S(X)$ is also even, since each $\floor{m^2/2}$ equals $2j^2$ or $2j(j+1)$. 

\begin{remark}{(Range of $\Phi$)}
Let $\RR P^2_{+2}$ be the mirror image of the surface $\RR P^2_{-2}$ in Step 2 above. The connected sum of $F$ with $\RR P^2_{+2}$ lowers $\Phi(F)$ by $2$, and the connected sum with $\RR P^2_{-2}$ leaves it unchanged.
 So, together with the surface $\NX$ of \S\ref{constrsec}, the theorem shows that the values of $\Phi$ are exactly the integers $S(X) - 2j$ for $j\geq 0$, and that the maximum is attained by surfaces with arbitrarily large first Betti number. For $T(4,9)$ the invariants $(e,b_1)$ of Batson's surface $F_{4,9}$ are those of Lobb's M\"obius band summed with a copy of $\RR P^2$ with normal Euler number $-2$, so among surfaces with $\Phi(F)=S(X)$ the one built from pinches need not have the smallest first Betti number.
\end{remark}

\begin{remark}{(Disconnected surfaces)}\label{connrem}
Some care is needed when $F$ is disconnected. A closed component which is a copy of $\RR P^2$ with normal Euler number $-2$ in a small ball adds $1$ to $-e(F)/2$ and does not change $H_1(F;\QQ)$. If $\kappa(F)$ is the number of components of $F$, the theorem holds for every compact $F$ with $\pa F = \LX$ when $b_1(F)-r+1$ is replaced by $\gamma(F) := 2\kappa(F)-r-\chi(F)$. Indeed, joining two components by a tube in the interior of $B^4$ changes neither $e$ nor $\gamma$ (Lem. \ref{constrtubelem}(b)), and for connected $F$ we have $\gamma(F) = b_1(F)-r+1$.
\end{remark}

The proposition below collects what can be said when $F$ is orientable. Its proof does not use Thm. \ref{lrsthm}.

\begin{prop}\label{boundorientprop}
Suppose that $F$ is orientable of genus $g$. Orient $F$, let $\mathcal{A}$ be the set of branches on which the boundary orientation of $F$ is the reverse of the orientation of $\LX$, and set $a_P := \sum_{i\in\mathcal{A}} m_{P,i}$ and $b_P := m_P - a_P$. Then
$$\Phi(F) = \sum_P 2a_Pb_P - 2g.$$
In particular $\Phi(F)\leq S(X) - 2g$, and $\Phi(F) = S(X)$ if and only if $g = 0$ and $\vnp{a_P - b_P}\leq 1$ for every $P$.
\end{prop}
\begin{proof}
Orient $F$, and put $\epsilon_i=-1$ for $i\in\mathcal{A}$ and $\epsilon_i=1$ otherwise, so that $\Lambda_{\mathcal{A}}:=\sum_{i<j}\epsilon_i\epsilon_j\lk(K_i,K_j)$ is the linking sum of $\partial F$ with its boundary orientation. Let $F'$ be the push-off of $F$ which restricts to the Seifert push-off $K_i'$ of each component. By Lem. \ref{pairinglem} with $Z = B^4$,
\begin{equation}\label{boundorienteq}
e(F) = F\cdot F' = \sum_{i\ne j}\epsilon_i\epsilon_j\lk(K_i,K_j') + \sum_i\lk(K_i,K_i') = 2\Lambda_{\mathcal{A}},
\end{equation}
because the second sum is zero. Since $b_1(F) - r + 1 = 2g$, this gives
\begin{align*}
\Phi(F) &= \Lambda - \Lambda_{\mathcal{A}} - 2g = \sum_{i<j}(1-\epsilon_i\epsilon_j)\lk(K_i,K_j) - 2g\\
&= 2\sum_{i\in\mathcal{A},\, j\notin\mathcal{A}}\lk(K_i,K_j) - 2g = \sum_P 2a_Pb_P - 2g.
\end{align*}
The last equality is obtained by applying Noether's formula, the first equation of \eqref{boundnoethereq}, to each pair:
$$\sum_{i\in\mathcal{A},\, j\notin\mathcal{A}}\lk(K_i,K_j) = \sum_{i\in\mathcal{A},\, j\notin\mathcal{A}}\sum_P m_{P,i}m_{P,j} = \sum_P\Big(\sum_{i\in\mathcal{A}} m_{P,i}\Big)\Big(\sum_{j\notin\mathcal{A}} m_{P,j}\Big) = \sum_P a_Pb_P.$$
The last statements follow from using $a_P + b_P = m_P$ together with the algebraic identity $\floor{(a_P+b_P)^2/2} - 2a_Pb_P = \floor{(a_P-b_P)^2/2}\geq 0$, where equality holds if and only if $\vnp{a_P-b_P}\leq 1$.
\end{proof}

\begin{defn}\label{sharpdef}
A connected surface $F\subset B^4$ with $\pa F=\LX$ and $\Phi(F)=S(X)$ is called {\em sharp}.
\end{defn}

In Thm. \ref{nxthm} we construct a sharp surface $\NX$ for each singularity $X$.

\section{The surface \texorpdfstring{$\NX$}{N(X)}}\label{constrsec}

In this section we construct a sharp surface $\NX$, which proves the second half of the theorem of \S\ref{introsec}.

\begin{thm}\label{nxthm}
For every reduced plane curve germ $X$ with $r$ branches, there is a connected surface $\NX\subset B^4$ with $\pa\NX=\LX$ and $\Phi(\NX)=S(X)$. Moreover, if $\pi$ is the number of pinches in the construction of $\NX$ then
$$b_1(\NX)=r-1+\pi\conj{ and }e(\NX)=-2\bigl(S(X)-\A+\pi\bigr).$$
\end{thm}

The idea behind the construction of $\NX$ is as follows. First recall that the link $\LX$ of $X$ can be inductively assembled from torus links by a finite tree of cabling operations \cite{EN,Le}, \cite[Thm. 5.4.2]{Wall}.
 The surface $\NX$ is also organized around this tree. Each vertex of the tree has a solid torus which contains some of the branches. 
 It is inside of these solid tori that we construct the pieces of $\NX$. Each piece
consists of a sequence of band moves: Batson's pinches \cite{Bat, JVC} or bands
joining adjacent tori. It is a cobordism from the branches of the link in the solid
torus to either the empty link or the core curve, depending on
parity. After constructing $\NX$, we prove that it is sharp, $\Phi(\NX)=S(X)$, by
summing the contributions of these pieces over the tree.
 
This section is organized as follows: \S\ref{cabtreesec} introduces the tree with an example, \S\ref{cablinksec} describes it in general and \S\ref{constrEulersec} computes the relative Euler numbers of the moves. The movie at a vertex is given in \S\ref{cabmoviesec} and its contribution to $\Phi$ is computed in \S\ref{cabphisection}. Thm. \ref{nxthm} is proven in \S\ref{cabproofsec}. \S\ref{cabexsec} contains examples. 

\subsection{An example of a tree}\label{cabtreesec}

In \S\ref{cablinksec} we introduce a tree $T_X$ which parameterizes the geometry of the resolution of $X$ and the topology of its link $L_X$. But before getting into details, we discuss here an example which illustrates all of the main ideas.

Let $X=X_1\cup X_2\cup X_3\cup X_4$ be the singularity corresponding to
$$ (y^3-x^4)\big((y-x^2)^3-x^4\big)(y^3+x^4)(y^3-x^5)=0.$$
The branches are parameterized by $x=t^3$ and, in order, $y=t^4$, $y=t^4+t^6$, $y=-t^4$ and $y=t^5$.

\begin{figure}[htb]
\centering
\begin{tikzpicture}[scale=1.05]
\draw[black!55,line width=1.1pt] (-0.25,1.25) .. controls (0.25,0.6) and (0.3,-0.4) .. (0.1,-1.1);
\draw[black!55,line width=1.1pt] (-0.35,0)--(5.15,0);
\draw[black!55,line width=1.1pt] (4.45,-0.75) .. controls (5.0,1.5) and (5.8,1.5) .. (6.35,-0.75);
\draw[black!55,line width=1.1pt] (5.65,0)--(9.05,0);
\draw[black!55,line width=1.1pt] (8.9,1.25) .. controls (8.4,0.6) and (8.35,-0.4) .. (8.55,-1.1);
\node[lab,anchor=south] at (-0.3,1.25) {$E_{(1,1)}$};
\node[lab,anchor=north] at (4.05,-0.08) {$E_{(3,4)}$};
\node[lab,anchor=south] at (5.4,1.0) {$E_{(2,3)}$};
\node[lab,anchor=north] at (6.95,-0.08) {$E_{(3,5)}$};
\node[lab,anchor=south] at (8.95,1.25) {$E_{(1,2)}$};
\draw[blue!70!black,line width=1.1pt] (1.3,-1.2)--(1.3,1.2);
\draw[blue!70!black,line width=1.1pt] plot[domain=-1.2:1.2,samples=40] ({1.3+0.42*\x*\x},\x);
\fill[blue!70!black] (1.3,0) circle (2pt);
\node[lab,blue!70!black,anchor=south] at (1.22,1.2) {$X_1$};
\node[lab,blue!70!black,anchor=south] at (1.98,1.2) {$X_2$};
\node[lab,blue!70!black,anchor=north east] at (1.22,-0.06) {$Y$};
\draw[red!70!black,line width=1.1pt] (3.2,-1.2)--(3.2,1.2);
\fill[red!70!black] (3.2,0) circle (2pt);
\node[lab,red!70!black,anchor=south] at (3.2,1.2) {$X_3$};
\draw[black,line width=1.1pt] (7.65,-1.2)--(7.65,1.2);
\fill (7.65,0) circle (2pt);
\node[lab,anchor=south] at (7.65,1.2) {$X_4$};
\end{tikzpicture}
\caption{The singularity $X$ of \S\ref{cabtreesec} after five blow-ups. The exceptional curve $E_{(p,q)}$ is the one on which branches with leading term $y=cx^{q/p}$ are resolved. The three marked points correspond to the children $Y$, $X_3$ and $X_4$ of $X$ in the tree.}\label{cabblowfig}
\end{figure}
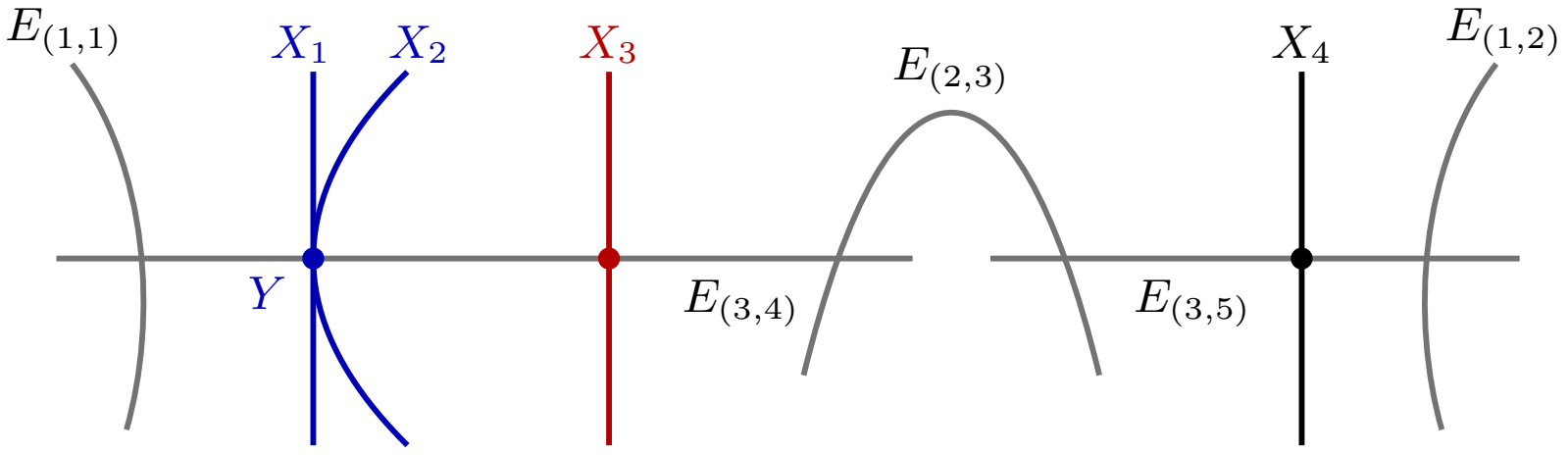

{\em Geometry:} The rule is to blow up until the leading term $y=cx^{q/p}$ of each branch of $X$ is resolved. This means that the branch meets the exceptional curve $E_{(p,q)}$ on which $y^p/x^q$ is a coordinate. This happens at the point where $y^p/x^q=c^p$.  $X$ has one child in the tree for each point where its strict transform meets the exceptional curves. The weight $w$ is the intersection number at this point. In this example the leading terms of $X_1,X_2,X_3,X_4$ are $x^{4/3}$, $x^{4/3}$, $-x^{4/3}$ and $x^{5/3}$ and they are resolved after five blow-ups, see Fig. \ref{cabblowfig}. The branch $X_4$ meets $E_{(3,5)}$ and the other three branches meet $E_{(3,4)}$. The branches $X_1$ and $X_2$ have $c^3=1$, so they pass through the same point. Near this point there are coordinates $(u,z)$ with $x=u^3$ and $y=u^4(1+z)$, in which $E_{(3,4)}$ is $u=0$ and the two branches form the germ $Y=\{z(z-u^2)=0\}$. The branch $X_3$ has $c^3=-1$, so it passes through a different point of $E_{(3,4)}$. So the root $X$ of the tree has three children, which are $Y$, $X_3$ and $X_4$. Both branches of $Y$ are transverse to $E_{(3,4)}$, so $Y$ has weight $2$. The last two children are smooth and transverse to the exceptional curves, so they have weight $1$ and there is nothing more to do. The rule is now applied to $Y$. Its two branches are tangent and they are separated by two more blow-ups, so $Y$ has the two children $X_1$ and $X_2$.

{\em Topology:} The link of each vertex in the tree is a closed braid $\beta$ in a solid torus $V$. The index of $\beta$ is the weight $w$. For the root the solid torus is $V=\{\vnp{x}=\e,\ \vnp{y}\leq\eta\}$, because $X$ meets the axis $x=0$ only at the origin. For a child it is defined in the same way, using coordinates $(u,z)$ centered at the point where the child meets the exceptional curve $u=0$. The solid torus of a child is contained in the solid torus $V$ of its parent. If the leading term of the child is $y=cx^{q/p}$ then its solid torus is a tubular neighborhood of the curve $y=cx^{q/p}$ in $V$, which winds $p$ times in $x$ and $q$ times in $y$. For the children of the root this curve is the torus knot $T(p,q)$. The solid tori of the children are disjoint and they are arranged according to the rules below.
\begin{enumerate}
\item {\em Parallel.} Children with the same $(p,q)$ are placed along parallel copies of the same curve.
\item {\em Nested.} Children with different $(p,q)$ are placed along curves in nested solid tori. The larger $q/p$ is on the inside.
\item {\em Cabled.} A child with $w=1$ contributes the $(p,q)$ torus knot in $V$ to the link of its parent. A child with $w>1$ contributes the cable of this torus knot by the closed braid $\beta$ of the child. This means that the $w$ strands of $\beta$ run along the torus knot, with the framing given by the torus.
\end{enumerate}
The child has $w$ strands because the disks $u=\hbox{const.}$ in its solid torus are parallel copies of the exceptional curve $u=0$, so each of them meets the child in $w$ points.

In this example the children $Y$, $X_3$ and $X_4$ of the root are placed along the torus knots $T(3,4)$, $T(3,4)$ and $T(3,5)$. The first two are parallel. The third is nested inside of them, because $\e^{5/3}<\e^{4/3}$ when $\vnp{x}=\e$. The children $X_3$ and $X_4$ have weight $1$, so they are just the torus knots $T(3,4)$ and $T(3,5)$. The child $Y$ has weight $2$. Its branches $X_1$ and $X_2$ differ by the smaller term $t^6$, so they run together along the other copy of $T(3,4)$. The rule applied to $Y$ says that they are parallel curves with $(p,q)=(1,2)$ in the solid torus of $Y$. So $\LX$ is the closure of a braid with $3\cdot 2+3\cdot 1+3\cdot 1=12$ strands.

\begin{figure}[htb]
\centering
\begin{tikzpicture}[scale=.92]
\node[lab] (X) at (0,1.9) {$X$};
\node[lab,blue!70!black] (Y) at (-3,0) {$Y$};
\node[lab,red!70!black] (X3) at (0,0) {$X_3$};
\node[lab] (X4) at (3,0) {$X_4$};
\node[lab,blue!70!black] (X1) at (-4,-1.9) {$X_1$};
\node[lab,blue!70!black] (X2) at (-2,-1.9) {$X_2$};
\draw (X)--(Y) node[tlab,midway,left=4pt] {$(3,4),\ w=2$};
\draw (X)--(X3) node[tlab,pos=.72,anchor=center,fill=white] {$(3,4),\ w=1$};
\draw (X)--(X4) node[tlab,midway,right=4pt] {$(3,5),\ w=1$};
\draw (Y)--(X1) node[tlab,midway,left=3pt] {$(1,2),\ w=1$};
\draw (Y)--(X2) node[tlab,midway,right=3pt] {$(1,2),\ w=1$};
\begin{scope}[xshift=6.4cm]
\draw[black!45] (0,0) circle (2);
\draw[black!45,dashed] (0,0) circle (.78);
\foreach \ang in {0,120,240}{
\draw[blue!70!black,fill=blue!6] (\ang:2) circle (.33);
\fill[blue!70!black] (\ang:2) circle (2pt);
\fill[blue!70!black] ($(\ang:2)+(.205,0)$) circle (2pt);
\fill[red!70!black] (\ang+60:2) circle (2.5pt);
\fill[black] (\ang:.78) circle (2pt);
}
\end{scope}
\end{tikzpicture}
\caption{On the left is the tree $T_X$ of \S\ref{cabtreesec}. On the right are the twelve points of its braid over a positive $x$. The blue points are $X_1$ and $X_2$, and the three small disks are slices of the solid torus which contains the braid of $Y$. The red points are $X_3$, on a parallel copy of the same torus knot, and the black points are $X_4$, on an inner torus. Distances have been adjusted.}\label{cabmixfig}
\end{figure}
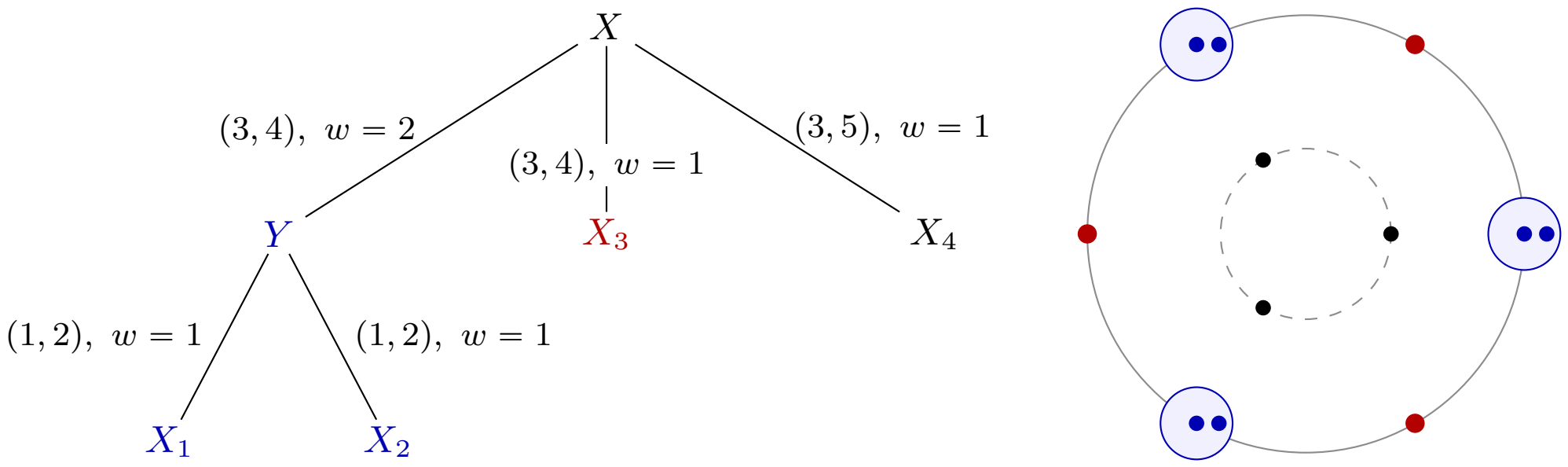

In Fig. \ref{cabmixfig} the edge to a child is labelled by the class $(p,q)$ of its curve and by its weight $w$. The surface $\NX$ is found in Ex. \ref{cabmixcontex}.

\subsection{The link from the tree}\label{cablinksec}

Here we fix conventions for curves on nested tori and recall how $\LX$ is recovered from the Puiseux parameterizations of the branches of $X$.

Let $V=S^1\times D^2$ be the solid torus $\{\vnp{x}=\e,\ \vnp{y}\leq\eta\}$ in the boundary of a small bidisk $\{\vnp{x}\leq\e,\ \vnp{y}\leq\eta\}$ inside of the Milnor ball $B^4$. We choose $\eta$ first and then $\e$ small enough for the curve to meet this boundary only in $V$, see \cite[\S\S5.2--5.3]{Wall}. After rounding corners this boundary is a $3$-sphere, which we identify with $S^3$. In it the core of $V$ is unknotted and the product framing of $V$ is zero. A curve on the torus $\vnp{y}=\rho$ has {\em class} $(p,q)$ when it winds $p$ times in $x$ and $q$ times in $y$. So the core of $V$ has class $(1,0)$, a meridian has class $(0,1)$ and, when $p$ and $q$ are coprime, the link of $y^p=x^q$ has class $(p,q)$. The same coordinates are used anew at every vertex of the tree. In particular, a class further down the tree is measured in the product coordinates supplied by the preceding cabling.

The lemma below records the linking numbers and framings of such curves.

\begin{lemma}\label{cabslopelem}
If $u=(p,q)$ and $v=(p',q')$ are curves on the tori of radii $\rho_u>\rho_v$, so that $u$ is outside of $v$, then $\lk(u,v)=qp'$. In particular, the torus framing of $u$ is
$$f(u):=\lk(u,u')=pq$$
where $u'$ is a parallel copy of $u$ on a nearby torus.
\end{lemma}
\begin{proof}
Let $c$ be the core of $V$. In the solid torus inside of $u$ the curve $v$ is homologous to $p'c$, and $\lk(u,c)=q$ because $u$ winds $q$ times around $c$. So $\lk(u,v)=p'\lk(u,c)=qp'$. The second claim is the case $v=u'$.
\end{proof}

We now describe the tree $T_X$ in general and its relationship to the link $\LX$. Each vertex of $T_X$ is labelled by a curve germ $Y$ with coordinates $(x,y)$, where no branch of $Y$ is contained in the axis $x=0$. The root is $X$ and its axis is transverse to the tangent cone. Every other vertex is a germ which occurs in an iterated blow-up of its parent, and its axis is the exceptional curve, to which it may be tangent. Branching occurs when branches of $Y$ separate, and the leaves are single smooth branches which are transverse to the axis. The link of $Y$ is the closure of the braid traced by $Y$ in $V$ over the circle $\vnp{x}=\e$. For the root this is $\LX$. The edge from $Y$ to a child is labelled by a primitive vector $(p,q)$ and a weight $w$. This means that the braid of the child has $w$ strands and is placed along a curve of class $(p,q)$ in the braid of $Y$. So the labelled tree determines $\LX$. It remains to describe the children of $Y$ and the position of their braids in $V$, using the Puiseux parameterizations of the branches.

Write $x=t^{d_i}$ on the branch $i$. If there is just one branch and $d_i=1$ then the vertex is a {\em leaf}. Its braid is a graph over the circle, which is isotopic in $V$ to the core. Otherwise consider the first nonzero term of $y$ on each branch. Two adjustments may be made first. A polynomial $g(x)$ may be subtracted from all of the series at once, for example to remove terms which they have in common. If one of the series is identically zero, add to all of them a common monomial of larger order than all of the leading orders in use. Both are translations $y\mapsto y-g(x)$ of the disks of the braid, which can be cut off near the boundaries of the disks. Now write
\begin{equation}\label{cablead}
 x=t^{p_j n_i},\qquad y=t^{q_j n_i}(c_i+\cdots) \conj{ where }
 c_i\ne0 \conjj{ and } (p_j,q_j)=1 .
\end{equation}
Two branches belong to the same {\em group} when both the primitive vector $v_j=(p_j,q_j)$ and the number $c_i^{p_j}$ agree. The groups are indexed by $j$. After replacing $t$ by a $d_i$-th root of unity times $t$, the coefficients in the group $j$ are equal to a common $c_j$. The three rules below say where the groups are placed in $V$. Fig. \ref{cabmixfig} shows all three in an example.

\begin{enumerate}[(i)]
\item {\em Nesting.} The groups are placed in increasing order of $q_j/p_j$ from the outside to the inside. To first order their radii are $\vnp{c_j}\e^{q_j/p_j}$.
\item {\em Adjacent solid tori.} Groups of equal slope with distinct $c_j^{p_j}$ lie in disjoint small solid tori about parallel copies of the torus knot of class $v_j$. These can be drawn on consecutive concentric tori in any order, because the parameters $c_j^{p_j}$ can be moved in $\CC^*$ without collision.
\item {\em Cabling.} The group $j$ lies in a solid torus $V_j$ with coordinates $(u,z)$ given by
\begin{equation}\label{cabchart}
 x=u^{p_j},\qquad y=u^{q_j}(c_j+z).
\end{equation}
On the branch $i$ of this group, $u=t^{n_i}$ and $z$ is the series which remains after the division and subtraction in Eqn. \eqref{cablead}. So the group is the braid of a germ $Y_j$ in the coordinates $(u,z)$, which is a {\em child} of $Y$ in the tree. Its total winding in $u$ is the {\em weight} $w_j:=\sum_{i\in j} n_i$. The branches of a group are processed together.
\end{enumerate}

When $\vnp{u}=\e^{1/p_j}$ and $\vnp{z}$ is sufficiently small, Eqn. \eqref{cabchart} is an embedding of a solid torus. The $p_j$ possible values of $u$ over a fixed $x$ give disjoint disks because $p_j$ and $q_j$ are coprime, and the solid tori of different groups are disjoint by (i) and (ii). A curve on which $z$ is a small nonzero constant is a parallel copy of the core of $V_j$ and it links the core $p_jq_j$ times. So $V_j$ is embedded with product framing $f(v_j)$, not zero. In particular, a curve of class $(k,l)$ in $V_j$ is the $(k,\,l+kp_jq_j)$ cable of the core with respect to the Seifert framing of the core in the sphere of this vertex. This conversion is made once at each change of coordinates, see \cite[\S5.4]{Wall} for the framing convention in iterated cablings.

The tree is finite. Only finitely many terms of each series are needed, for example those of finite Puiseux representatives which retain the characteristic and separation terms \cite[Prop. 5.3.2, Cor. 5.3.3]{Wall}. A step with $p_j>1$ decreases the degree over the distinguished coordinate. While $p_j=1$, common integral terms can be skipped until the branches separate or the denominator changes, and for a branch of degree greater than one the denominator must change because the parameterization is primitive. Thus common integral terms may be removed by translation before forming the next edge of the tree. If such an edge has already been formed, its framing and multiplicity contributions must be retained.

\begin{remark}\label{cabinputrem}
The tree can also be read from the resolution of $X$. Mark the curves $x=0$ and $y=0$ by $(1,0)$ and $(0,1)$. When the corner between two curves with marks $l$ and $r$ is blown up, mark the new exceptional curve by $l+r$. Follow a branch through the corners up to its first point on the open part of an exceptional curve. The mark of this curve is $v_j$, and $n_i$ is the intersection number of the branch with the curve at this point. Different open points on the same curve give the groups of (ii), and the branches through one open point form the child of (iii), with the exceptional curve as its axis. So one edge of the tree usually corresponds to several blow-ups. This is the chart computation in the proof of Lem. \ref{cabvectorlem}.
\end{remark}

\subsection{Relative Euler numbers}\label{constrEulersec}

In this subsection we collect the properties of relative Euler numbers and compute them for the moves of the construction.

Let $F$ be a surface in a compact oriented $4$-manifold $W$. A {\em framing} $s$ along $\partial F$ is a nonzero normal section of $\partial F$ in $\partial W$, up to homotopy. Transversality identifies this normal bundle with $\nu_F|_{\partial F}$. The orientation of $W$ identifies the orientation systems of $TF$ and $\nu_F$, so the zeros of a generic extension of $s$ have signs even if $F$ is non-orientable. Write $e(F;s)$ for their sum over all components. On a sphere which bounds a ball we record a framing by the linking number of the curve with its push-off, using the boundary orientation of the ball even when it is an inner ball. The Seifert framing of each knot is zero, as in Def. \ref{eulerdef}.

\begin{lemma}\label{constrElem}
The relative Euler number is invariant under isotopy with the framing carried along. It has the following properties.
\begin{enumerate}[(E1),nosep]
\item If a separating hypersurface $Q$ cuts $W$ into $W_1,W_2$ and is transverse to $F$, use the same framing $t$ of $F\cap Q$ on the two pieces. Then
$$e(F;s)=e(F\cap W_1;s,t)+e(F\cap W_2;s,t).$$
\item If $F$ lies in a $3$-manifold $Y\subset W$ and there is a nonzero field along $F$ which is normal to $Y$ and tangent to $\partial W$ along $\partial F$, then the induced framing $s'$ satisfies $e(F;s')=0$.
\item Increasing one framing by $k$ adds $k$ to $e$ on an outer sphere and subtracts $k$ on an inner sphere.
\item A smooth complex graph disk in a ball has Euler number zero for its Seifert framing.
\end{enumerate}
\end{lemma}
\begin{proof}
Transport a generic section to prove invariance and glue sections which agree on the cut to prove (E1). In (E2) the field itself extends the framing. For (E3) the difference of the two counts is the winding of the change of section on a collar. To fix the sign, along $y=0$ in the unit ball the section in the $y$ direction given by $x$ has winding one and one positive zero. The inner boundary has the opposite orientation. For (E4), translate the graph $y=h(x)$ to $y=h(x)+\delta$ for small $\delta\ne0$. This gives a disjoint parallel disk, and its boundary has linking number zero with the original boundary by the intersection formula.
\end{proof}

A {\em movie} is a surface in $V\times\I$, read from the outer sphere to the inner one. For all local calculations $V$ is embedded with product framing zero. The number $e$ of a movie uses the zero framings at both ends, so it is additive under composition by (E1). For a movie with $\kappa$ components, $r$ input circles and $s$ output circles put
$$\gamma:=2\kappa-r-s-\chi.$$
We require every component to contain an input and to carry at most one output. Capping the outputs by abstract disks preserves $\gamma$. So $\gamma$ is additive when a movie is attached to distinct components along its input circles; this also follows by counting components and using the additivity of $\chi$ along circles. When there are no outputs, $\gamma$ is the number of Rem. \ref{connrem}.

The next lemma contains the two moves which do not change $\gamma$.

\begin{lemma}\label{constrtubelem}
\begin{enumerate}[(a),nosep]
\item If two parallel curves of class $u$ lie on adjacent tori then the annulus between them, pushed into $V\times\I$, has $e=-2f(u)$ and $\gamma=0$.
\item A tube in the interior which joins distinct components preserves $e$ and $\gamma$.
\end{enumerate}
\end{lemma}
\begin{proof}
{\em For (a):} Move the two curves to one torus, where they bound an annulus. The normal to the torus is a section over the annulus with framing $f(u)$ at each end, so the Euler number is zero for these framings by (E2). Both ends are on the outer sphere, so (E3) gives $-2f(u)$ for the zero framings. There are two inputs, no outputs and $\chi=0$.

{\em For (b):} Use a small product neighborhood of the arc along which the components are joined, with the end disks straightened. Extend their unoriented planes along the arc in its normal $3$-space and form the tube in this $3$-dimensional neighborhood. A common normal field gives zero for the removed disks and for the tube, with the same framings at the cuts, so $e$ is unchanged by (E1) and (E2). Both $\chi$ and $2\kappa$ decrease by two.
\end{proof}

Two more moves in a collar of a torus suffice for the construction. We call the first a {\em pinch} and the second a {\em merge}.

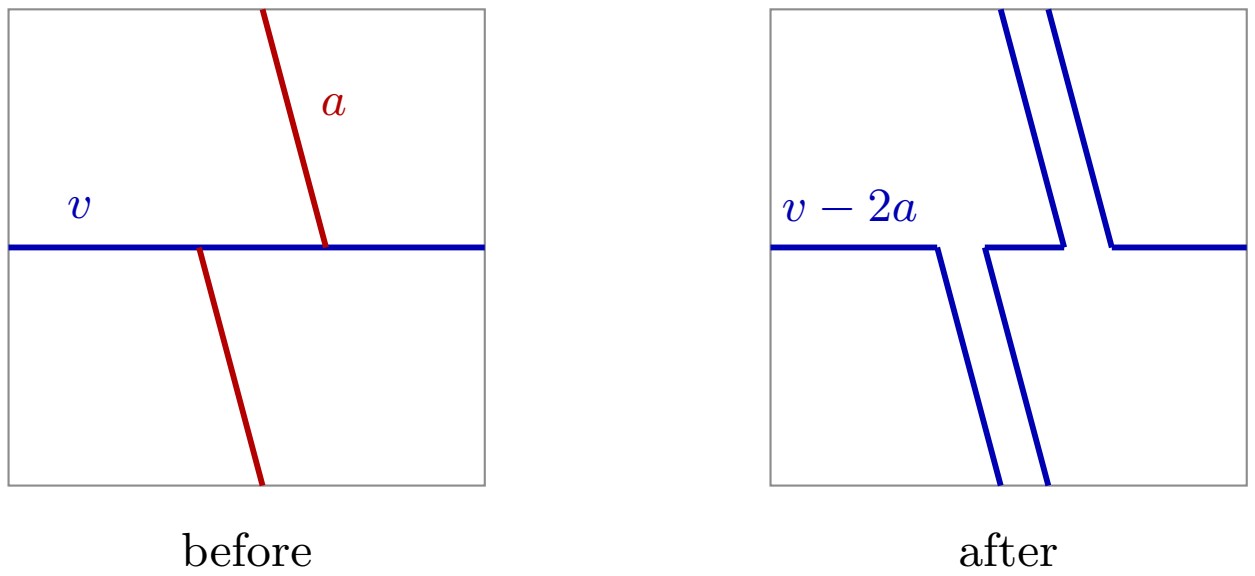
\begin{figure}[htb]
\centering
\begin{tikzpicture}[scale=1.05]
\begin{scope}
\draw[black!45] (0,0) rectangle (3,3);
\draw[st] (0,1.5)--(3,1.5);
\draw[red!70!black,line width=1.1pt] (2.0,1.5)--(1.6,3);
\draw[red!70!black,line width=1.1pt] (1.6,0)--(1.2,1.5);
\node[lab,blue!70!black] at (0.45,1.75) {$v$};
\node[lab,red!70!black] at (2.05,2.4) {$a$};
\node[lab] at (1.5,-0.4) {before};
\end{scope}
\begin{scope}[xshift=4.8cm]
\draw[black!45] (0,0) rectangle (3,3);
\draw[st] (2.15,1.5)--(3,1.5);
\draw[st] (0,1.5)--(1.05,1.5);
\draw[st] (1.35,1.5)--(1.85,1.5);
\draw[st] (1.85,1.5)--(1.45,3);
\draw[st] (1.45,0)--(1.05,1.5);
\draw[st] (2.15,1.5)--(1.75,3);
\draw[st] (1.75,0)--(1.35,1.5);
\node[lab,blue!70!black] at (0.5,1.75) {$v-2a$};
\node[lab] at (1.5,-0.4) {after};
\end{scope}
\end{tikzpicture}
\caption{The pinch of Lem. \ref{cabmovielem}(i). The square is the torus of $v$ with opposite sides identified, drawn in the basis in which $v$ is horizontal and $a$ is vertical. On the left the blue curve is $v$ and the red arc is the core of the band. The arc runs once around the torus in the direction of $a$ and ends slightly to the left of where it starts. On the right is the result of the band move, a single curve which runs once along $v$ and twice along the arc.}\label{cabpinchfig}
\end{figure}

\begin{lemma}{(Pinch and merge)}\label{cabmovielem}
\begin{enumerate}[(i)]
\item If $v$ and $a$ form an integral basis then one band on the torus of $v$ changes a curve of class $v$ to a curve of class $v-2a$, up to sign. Its trace has
$$e=f(v-2a)-f(v) \conj{ and } \gamma=1.$$
\item If $u=(p,q)$ and $v=(p',q')$ are curves on adjacent tori, with $u$ outside of $v$ and $\vnp{\det(u,v)}=1$, then one band between them gives a curve of class $u-v$, up to sign. Its trace has $\gamma=0$ and
\begin{equation}\label{cabmergeeq}
 e=-2qp'=f(u-v)-f(u)-f(v)+\det(u,v).
\end{equation}
\end{enumerate}
\end{lemma}
\begin{proof}
{\em For (i):} See Fig. \ref{cabpinchfig}. Cut the torus along $v$. The curve $a$ gives an arc across the resulting annulus, and a thin rectangle about this arc is a band which joins the two sides of $v$. To see the class of the result, draw $v$ horizontally and $a$ vertically, with one end of the arc slightly to the left of the other. After the band move there is one curve. It runs once along $v$ and twice along the arc, in the same direction both times, so its class is $v-2a$ up to sign. This is the usual pinch \cite{Bat,JVC}. The saddle lies in the torus times an interval and the normal to the torus extends across it. So $e=0$ for the torus framings by (E2), and (E3) gives the difference of the framings. There is one saddle on a connected surface with one input and one output, so $\chi=-1$ and $\gamma=1$.

{\em For (ii):} The projections of the two curves to the torus of arguments meet once. Attach a band along the radial interval between the two curves at this crossing. There are two such bands, one for each smoothing of the crossing, and we choose the one which gives the difference $u-v$. The projection of the result is a simple closed curve, so the result can be placed on one intermediate torus. The trace is a pair of pants, which we orient by reversing the orientation of $v$. Its relative Euler number is the linking number of the outer link with its parallel minus the linking number of the inner curve with its parallel. This follows from Lem. \ref{pairinglem}, after capping the inner end and subtracting the intersections of the caps. With the zero framings only the two mixed terms of the outer link $u\cup -v$ remain, and each is $-\lk(u,v)=-qp'$ by Lem. \ref{cabslopelem}. The second equality of Eqn. \eqref{cabmergeeq} is obtained by multiplying out $f(u-v)=(p-p')(q-q')$. There is one saddle on a connected surface with two inputs and one output, so $\gamma=0$.
\end{proof}

Notice that the determinant in Eqn. \eqref{cabmergeeq} changes sign when the order of the two tori is exchanged. This sign is what distinguishes the first two rows of the table in \S\ref{cabmoviesec}.

\subsection{The cabling movie}\label{cabmoviesec}

At each vertex we construct a movie from the braid of the vertex to the empty link or to one core of $V$. At a leaf the winding is one and we use the isotopy of a graph to the core. At any other vertex the output is a core exactly when the total winding $\sum_j p_jw_j$ is odd.

Suppose that the movies of the children have been constructed. Insert them in the disjoint solid tori $V_j$ of Eqn. \eqref{cabchart}. What remains is one curve of class $v_j$ for each $j$ with $w_j$ odd. Cancel parallel pairs by Lem. \ref{constrtubelem}(a). We are left with a set $A$ of primitive vectors, one curve for each, in increasing order of slope from the outside to the inside. Whenever a move below produces a curve whose class is already in $A$, the two copies are cancelled immediately in the same way. So $A$ remains a set, and adjoining a vector to $A$ is addition modulo two.

The reduction of $A$ uses only its vectors. In the closed quadrant of nonnegative vectors write
$$U:=(1,0),\qquad V_0:=(0,1),\qquad H:=(1,1) \conj{ and } \vnp{(p,q)}_1:=p+q.$$
A vector is {\em positive} when both of its entries are positive. The classes $U$ and $V_0$ are the two ends of the order. A curve of class $V_0$ at the inner end bounds a meridian disk there and is capped at once. A curve of class $U$ at the outer end waits until the other curves have been processed.

If $v$ is a primitive positive vector then there is a unique unordered pair of nonnegative vectors $a,b$ such that
$$v=a+b \conj{ and } \vnp{\det(a,b)}=1.$$
These are the {\em Farey parents} of $v$. For $v=(p,q)$ one parent is the vector $(i,j)$ with $iq-jp=1$, $1\le i\le p$ and $0\le j<q$, and the other is $v-(i,j)$. Existence and uniqueness follow by reduction modulo $p$; when $p=1$ we have $i=1$. Unless $v=H$ one parent dominates the other in both coordinates, because two incomparable nonnegative vectors with determinant $\pm1$ must be $U$ and $V_0$. Call the larger parent $b$ and put
\begin{equation}\label{cabfamily}
 a':=b-a \conj{ so that } b=a+a',\qquad v=2a+a' \conj{ and } v':=a+2a'.
\end{equation}
So $a$ and $a'$ are the parents of $b$, and $v=a+b$ and $v'=a'+b$ are the two vectors which have $b$ as their larger parent. These five vectors bound an interval of slopes, in the order
$$a,\quad v,\quad b,\quad v',\quad a'$$
or its reverse. For example, the vector $v=(3,4)$ has $a=(1,1)$, $b=(2,3)$, $a'=(1,2)$ and $v'=(3,5)$.

The lemma below says that, for a suitable choice of $v$, no other curve lies between $a$ and $a'$.

\begin{lemma}\label{cabempty}
Among the positive vectors $v\ne H$ in $A$ choose one for which $\vnp{b}_1$ is largest. Then the only vectors of $A$ which can lie strictly between $a$ and $a'$ are $v$, $b$ and $v'$.
\end{lemma}
\begin{proof}
Between the neighbors $a$ and $a'$ insert their sum $b$, and continue in the two subintervals. This lists all of the primitive vectors strictly between $a$ and $a'$, because in the basis $a,a'$ finding a given vector by these subdivisions subtracts the smaller coefficient from the larger. Each inserted vector has the two ends of its subinterval as its Farey parents. After $b$, the first insertions are $v$ and $v'$. Any later insertion has a parent of size strictly greater than $\vnp{b}_1$. In particular it is not $H$, whose parents have size one, and it is not in $A$ by the choice of $v$.
\end{proof}

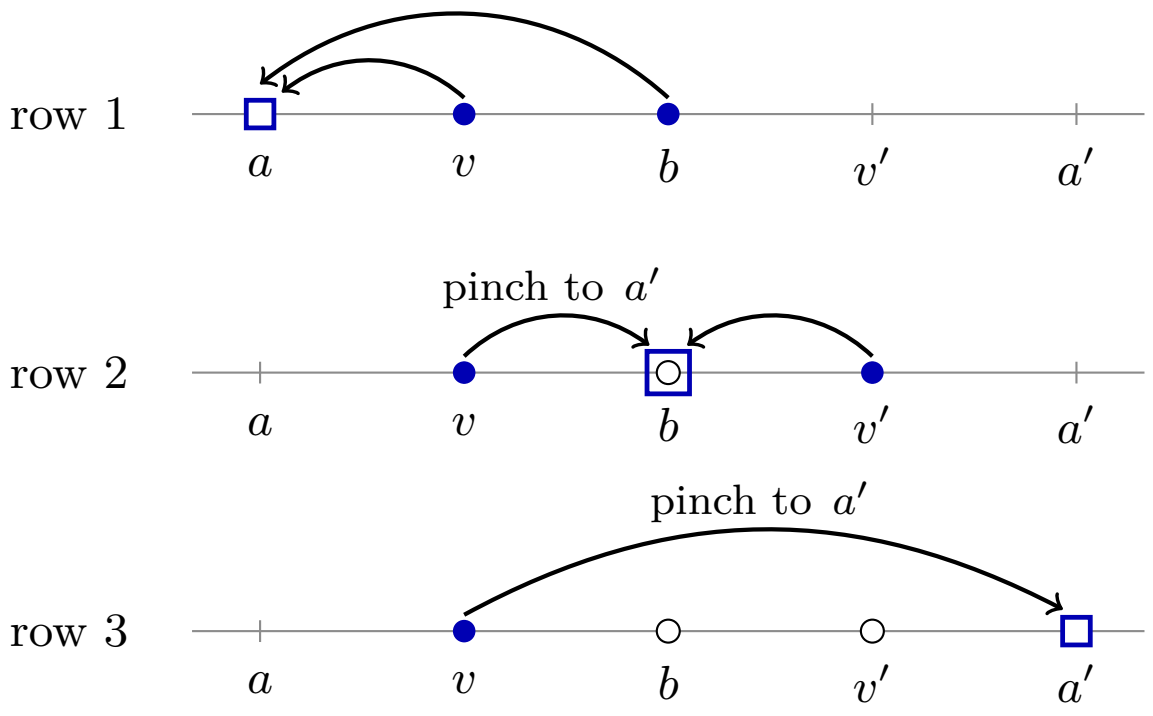
\begin{figure}[htb]
\centering
\begin{tikzpicture}[scale=0.9]
\foreach \row/\yy in {1/0,2/-1.9,3/-3.8}{
 \begin{scope}[yshift=\yy cm]
 \draw[black!45] (-0.5,0)--(6.5,0);
 \foreach \xx/\name in {0/{$a$},1.5/{$v$},3/{$b$},4.5/{$v'$},6/{$a'$}}{
   \draw[black!45] (\xx,-0.08)--(\xx,0.08);
   \node[lab] at (\xx,-0.38) {\name};
 }
 \node[lab,anchor=east] at (-0.9,0) {row \row};
 \end{scope}}
\node[bdot] at (1.5,0){}; \node[bdot] at (3,0){};
\node[draw=blue!70!black,fill=white,line width=0.9pt,inner sep=2.6pt] (o1) at (0,0){};
\draw[->,line width=0.8pt] (1.5,0.12) to[bend right=40] (0.16,0.16);
\draw[->,line width=0.8pt] (3,0.12) to[bend right=40] (0.0,0.22);
\node[bdot] at (1.5,-1.9){}; \node[bdot] at (4.5,-1.9){};
\draw[black,fill=white] (3,-1.9) circle (2.4pt);
\node[draw=blue!70!black,line width=0.9pt,inner sep=4pt] at (3,-1.9){};
\draw[->,line width=0.8pt] (1.5,-1.78) to[bend left=40] node[tlab,above]{pinch to $a'$} (2.86,-1.7);
\draw[->,line width=0.8pt] (4.5,-1.78) to[bend right=40] (3.14,-1.7);
\node[bdot] at (1.5,-3.8){};
\draw[black,fill=white] (3,-3.8) circle (2.4pt);
\draw[black,fill=white] (4.5,-3.8) circle (2.4pt);
\node[draw=blue!70!black,fill=white,line width=0.9pt,inner sep=2.6pt] at (6,-3.8){};
\draw[->,line width=0.8pt] (1.5,-3.68) to[bend left=28] node[tlab,above]{pinch to $a'$} (5.9,-3.64);
\end{tikzpicture}
\caption{The three rows of Eqn. \eqref{cabtable}. Each line is the interval of slopes from $a$ to $a'$, which runs from the outside to the inside or the reverse. A blue dot is a curve which is used by the row, a white dot is a position which the condition of the row requires to be empty, and the square is the position of the output. In the first row $v$ and $b$ merge to $a$. In the second row $v$ is pinched to $a'$ on its own torus and then merges with $v'$ to give $b$. In the third row $v$ is pinched to $a'$, which then moves across the empty positions of $b$ and $v'$.}\label{cabtablefig}
\end{figure}

Choose $v$ as in Lem. \ref{cabempty} and apply the first row of the table below whose condition holds. The second column shows only the curves which are used by the row. The third column defines a counter $D$, which is initially zero. We write $C$ for the number of pinches at this vertex.
\begin{equation}\label{cabtable}
\begin{array}{@{}lll@{}}
\toprule
\textnormal{Condition}&\textnormal{Move}&\Delta D\\
\midrule
 b\in A & v,b\ \longrightarrow\ v-b=a &1\\
 b\notin A,\ v'\in A & v,v'\ \longrightarrow\ a',v'\ \longrightarrow\ v'-a'=b &1\\
 b\notin A,\ v'\notin A & v\ \longrightarrow\ v-2a=a' &2\\
\bottomrule
\end{array}
\end{equation}
The first row is a merge. The third row is a pinch. In the second row, pinch $v$ to $a'$ {\em on the torus of $v$}, and merge the result with $v'$ before moving it past any other curve. The three rows are pictured in Fig. \ref{cabtablefig}.

We check that the merges are those of Lem. \ref{cabmovielem}(ii) and record the sign of the determinant in Eqn. \eqref{cabmergeeq}. Suppose that the order in Eqn. \eqref{cabfamily} is from the outside to the inside, so that $\det(a,a')=1$. In the first row $v$ is outside of $b$ and $\det(v,b)=\det(2a+a',a+a')=+1$. In the second row the curve of class $a'$ lies on the torus of $v$, so it is outside of $v'$, and
$$\det(a',v')=\det(a',a+2a')=-\det(a,a')=-1.$$
The same signs hold when the order is reversed. Then $\det(a,a')$ changes sign, and the outer and inner curves are exchanged.

By Lem. \ref{cabempty} each move has the empty collar which it requires. The output can then be moved to its position in the order, where it meets at most a curve of the same class. Each move strictly decreases the sum of the sizes of the vectors of $A$. Repeat until no positive vector other than $H$ remains. If $H$ remains, add one to $D$ and isotope $H$ to $U$ by shrinking its graph in the inner solid torus, which is now empty. Cancel two copies of $U$ if necessary. Caps, isotopies and annular cancellations do not change either counter.

More generally, if the only remaining positive vector is $(1,q)$ then the same isotopy to $U$ adds $q$ to $D$ and nothing to $C$. We allow this shortcut.

When a move has two inputs they lie on distinct components, because each component carries at most one output. So this condition is preserved by the moves. The winding in $x$ modulo two is preserved by each band and by each cancellation, so at the end there is one core when $\sum_j p_jw_j$ is odd and no curve when it is even. This completes the movie at the vertex.

At the root, cap the core, if there is one, by a disk in the inner ball. Then join the components of the resulting surface by tubes in the interior along disjoint arcs whose interiors miss the surface; such arcs exist by general position. This defines $\NX$.

\subsection{The contribution of a cabling}\label{cabphisection}

In this subsection we compute how much one vertex of the tree contributes to $\Phi$.

If $F$ is the movie of a vertex then set $\Phi(F):=-e(F)/2+\A(L)-\gamma(F)$, where $L$ is the input link of $F$ in the standard sphere. Order the groups by increasing slope and set
\begin{equation}\label{cabquadratic}
 B:=\sum_j p_jq_j w_j^2+2\sum_{j<k}q_jp_k w_jw_k.
\end{equation}
Equivalently, $B$ is the value on the weights $w_j$ of the quadratic form with matrix $\min(p_jq_k,q_jp_k)$. Let $F_j$ be the movies of the children and $L_j$ their input links.

\begin{prop}\label{cabadditive}
The contribution of the vertex is
\begin{equation}\label{cabmain}
 \Phi(F)-\sum_j\Phi(F_j)=\frac{B-D}{2}.
\end{equation}
More precisely,
\begin{align}
 e(F)&=\sum_j e(F_j)-\sum_j p_jq_j\sum_{i\in j} n_i^2+D-2C,\label{cabe}\\
 \gamma(F)&=\sum_j\gamma(F_j)+C.\nonumber
\end{align}
\end{prop}
\begin{proof}
Write $\epsilon_j\in\{0,1\}$ for $w_j$ modulo two.

{\em The inserted movies.} Inserting the solid torus $V_j$ changes the linking number of two curves in it, of windings $k$ and $l$, by $kl f(v_j)$. To see this, notice that the difference of the two linking numbers depends only on the classes of the curves in the solid torus, by using bounding chains there, and two product longitudes give the coefficient. This applies also to a curve and its parallel. So the zero framings which are used for $e(F_j)$ become the framings $n_i^2f(v_j)$ on the inputs and $\epsilon_jf(v_j)$ on the output. Resetting these to zero by (E3), where the sign at an output is opposite to the sign at an input, the inserted movies have total Euler number
$$\sum_j e(F_j)-\sum_j f(v_j)\sum_{i\in j} n_i^2+\sum_j\epsilon_j f(v_j).$$

{\em The linking numbers.} For curves in different solid tori the linking number is the product of the windings times the linking number of the cores, which is $q_jp_k$ for $j<k$ by Lem. \ref{cabslopelem}. So
\begin{equation}\label{cablinkeq}
 \A(L)-\sum_j\A(L_j)
 =\sum_j f(v_j)\!\!\sum_{\substack{i<i'\\i,i'\in j}}\!\! n_i n_{i'}
       +\sum_{j<k}q_jp_k w_j w_k .
\end{equation}

{\em The reduction.} Let $P$ be the sum of $f$ over the current curves, which is $\sum_j\epsilon_j f(v_j)$ before the parallel pairs are cancelled. For each move subtract the change in $P$ from its Euler number. By Lem. \ref{cabmovielem}(i) and Lem. \ref{constrtubelem}(a) the result is zero for a pinch and for an annular cancellation. It is also zero for the cap of a meridian, because $f(V_0)=0$, and for an isotopy of a curve between tori, which carries the torus framing along. For a merge it is the determinant in Eqn. \eqref{cabmergeeq}. So the three rows of Eqn. \eqref{cabtable} give $+1$, $-1$ and $0$. These are the values of $\Delta D-2\Delta C$, since the second and third rows each contain one pinch. Shrinking $(1,q)$ to the core is an isotopy which carries the zero framing to the zero framing, so its Euler number is zero, and it lowers $P$ by $q$. At the end $P=0$. So the Euler number of the reduction is
$$-\sum_j\epsilon_j f(v_j)+D-2C.$$
Adding this to the Euler number of the inserted movies gives Eqn. \eqref{cabe}. Only the pinches contribute to $\gamma$, which gives the second equation.

All together now,
\begin{align*}
\Phi(F)-\sum_j\Phi(F_j) &= -\frac{1}{2}\Bigl(e(F)-\sum_j e(F_j)\Bigr) + \Bigl(\A(L)-\sum_j\A(L_j)\Bigr) - C\\
&= \frac{1}{2}\sum_j p_jq_j\Bigl(\sum_{i\in j}n_i^2+2\!\!\sum_{\substack{i<i'\\i,i'\in j}}\!\! n_in_{i'}\Bigr) + \sum_{j<k}q_jp_kw_jw_k - \frac{D}{2}\\
&= \frac{1}{2}\sum_j p_jq_jw_j^2 + \sum_{j<k}q_jp_kw_jw_k - \frac{D}{2} = \frac{B-D}{2}.
\end{align*}
The second equality uses Eqns. \eqref{cabe} and \eqref{cablinkeq}, and the third uses $w_j=\sum_{i\in j}n_i$.
\end{proof}

\subsection{Comparison with the multiplicity sum}\label{cabproofsec}

In this subsection we show that one cabling contributes $B$ to the sum of the squares of the multiplicities and $D$ to the number of odd multiplicities. Thm. \ref{nxthm} follows from this and Prop. \ref{cabadditive}.

The lemma below describes the multiplicities at a vertex in terms of the vectors $v_j$.

\begin{lemma}\label{cabvectorlem}
Index coordinates by the primitive positive vectors $\tau$, and write $\tau=l+r$ with $\det(l,r)=1$ for the Farey parents of $\tau$ in order. If $v$ is a primitive vector in the closed quadrant then set
\begin{equation}\label{cabprofile}
 M_\tau(v):=\max\bigl(0,\min\{\det(l,v),\det(v,r)\}\bigr).
\end{equation}
The vector $M(v)=(M_\tau(v))_\tau$ has finite support and vanishes for $v=U,V_0$. Up to the points at which the children of Eqn. \eqref{cabchart} start, the multiplicities of the infinitely near points at a vertex are the nonzero entries of $\sum_j w_j M(v_j)$. Moreover,
\begin{align}
 M(\tau)&=M(l)+M(r)+\mathbf 1_\tau,\label{cabparents}\\
 M(u)\cdot M(v)&=\min(pq',qp')\conj{ for }
 u=(p,q) \conjj{ and } v=(p',q').\label{cabgram}
\end{align}
Here $\mathbf 1_\tau$ is the unit vector at $\tau$.
\end{lemma}

For example, $M(2,3)$ has the entries $2,1,1$ at $\tau=(1,1),(1,2),(2,3)$, which is the multiplicity sequence of the cusp.

\begin{proof}
{\em For the multiplicities:} Mark the curves $x=0$ and $y=0$ by $U$ and $V_0$. At a corner between curves with marks $l,r$ in order there are coordinates $(s,s')$ with
$$x=s^{l_1}(s')^{r_1} \conj{ and } y=s^{l_2}(s')^{r_2},$$
so the marks record the orders of $x$ and $y$ along the two curves. Substitution in the two charts of the blow-up shows that the new exceptional curve has mark $l+r$, between $l$ and $r$. A branch with orders $n_iv_j$ in $(x,y)$ has orders $n_i\det(v_j,r)$ and $n_i\det(l,v_j)$ in $(s,s')$ when $v_j$ is strictly between $l$ and $r$, and its multiplicity at the corner is their minimum. Otherwise the branch misses the corner. When the two orders are equal, the branch leaves the corners at a point on the open part of the new exceptional curve. The orders decrease by subtraction of the smaller from the larger, which proves that the support is finite.

It remains to identify the children. Let $(p,q)$ be the mark of an exceptional curve. The function $y^p/x^q$ restricts to a coordinate, or its inverse, on the open part of the curve, because either adjacent pair of marks has determinant one. Its value on a branch of the group $j$ is $c_j^p$. At this point $x$ is a unit times the $p$-th power of a local equation of the exceptional curve. Absorb a root of the unit into the equation and call it $u$. Then $z=y/u^q-c_j$ is a coordinate along the exceptional curve, which gives exactly Eqn. \eqref{cabchart}. So the branches with the same leading term pass through the same point, where they form the germ $Y_j$, and the multiplicities before this point are as stated. Extra centers of multiplicity one are allowed by Def. \ref{Sdef}.

{\em For Eqn. \eqref{cabparents}:} Let $\sigma$ be a vector which was inserted before $\tau$ on the way from $U,V_0$ to $\tau$. The function $M_\sigma$ is linear on either side of the ray of $\sigma$ within the cone of the parents of $\sigma$, and the cone spanned by $l,r$ lies on one side. So $M_\sigma(\tau)=M_\sigma(l)+M_\sigma(r)$. At $\tau$ itself the values on $\tau,l,r$ are $1,0,0$. Every other coordinate vanishes on all three, because the insertions which lead to $l$ and to $r$ are among those which lead to $\tau$.

{\em For Eqn. \eqref{cabgram}:} Consider two branches $y^p=\alpha x^q$ and $y^{p'}=\beta x^{q'}$ with generic nonzero constants, which are distinct when the slopes are equal. Their intersection multiplicity is $\min(pq',qp')$ by substitution, and they have no common point after leaving the corners. So Eqn. \eqref{cabgram} is Noether's formula, the first equation of \eqref{boundnoethereq}. When $u$ or $v$ is $U$ or $V_0$ both sides are zero.
\end{proof}

The next lemma identifies the counter $D$.

\begin{lemma}\label{caboddlem}
The counter $D$ is the number of odd entries of $\sum_j w_j M(v_j)$.
\end{lemma}
\begin{proof}
Work modulo two and write $M(A):=\sum_{v\in A}M(v)$. At the start of the reduction this is the vector of the lemma, because duplicate copies cancel. We show that each step decreases the size of the support of $M(A)$ by the increment of $D$. By Eqn. \eqref{cabparents}, in the interval of Eqn. \eqref{cabfamily} we have
\begin{align*}
 M(b)&=M(a)+M(a')+\mathbf 1_b,\\
 M(v)&=M(a)+M(b)+\mathbf 1_v,\\
 M(v')&=M(a')+M(b)+\mathbf 1_{v'} .
\end{align*}
The coordinates at $b,v,v'$ vanish on every vector outside the open interval, including $a$ and $a'$. By Lem. \ref{cabempty} no other vector of $A$ lies inside.

{\em First row:} If $b$ is in $A$ then $M(v)+M(b)=M(a)+\mathbf 1_v$, so replacing $v,b$ by $a$ removes $\mathbf 1_v$ and nothing else. This holds also when $v'$ is in $A$.

{\em Second row:} If $b$ is not in $A$ and $v'$ is then
$$M(v)+M(v')=M(b)+\mathbf 1_b+\mathbf 1_v+\mathbf 1_{v'}.$$
Before the move $M(A)$ has a zero at $b$ and ones at $v,v'$. After the move it has a one at $b$ and zeros at $v,v'$. The net decrease is one. This accounts for the negative determinant in the second row of Eqn. \eqref{cabtable}.

{\em Third row:} If neither $b$ nor $v'$ is in $A$ then $M(v)=M(a')+\mathbf 1_b+\mathbf 1_v$, so replacing $v$ by $a'$ removes $\mathbf 1_v$ and $\mathbf 1_b$.

Finally, $M(1,q)$ has $q$ entries equal to one by Eqn. \eqref{cabparents}, and the classes $U,V_0$ contribute nothing.
\end{proof}

\begin{proof}[Proof of Thm. \ref{nxthm}]
Let $Y$ be the germ at a vertex and $m_\tau$ the entries of $\sum_j w_jM(v_j)$. By Eqn. \eqref{cabgram} and Lem. \ref{caboddlem},
$$\sum_\tau m_\tau^2=B \conj{ and } \#\{\tau : m_\tau \textnormal{ odd}\}=D.$$
Since $\floor{m^2/2}=(m^2-1)/2$ for odd $m$, Lem. \ref{cabvectorlem} gives
$$S(Y)-\sum_j S(Y_j)=\sum_\tau\floor{m_\tau^2/2}=\frac{B-D}{2}.$$
This is the contribution of Prop. \ref{cabadditive}. Both $\Phi$ and $S$ are zero at a leaf, so by induction $\Phi(F)=S(X)$ for the movie $F$ of the root, and $\gamma(F)$ is the number $\pi$ of pinches. The cap of the final core has Euler number zero by (E4) and does not change $\gamma$. The connecting tubes preserve both numbers by Lem. \ref{constrtubelem}(b). Every component has an input, so the result is a connected surface with boundary $\LX$ and $\gamma=\pi$. This gives the two formulas of the theorem.
\end{proof}

\subsection{Examples}\label{cabexsec}

The first example is two nested torus knots, which uses both a pinch and a merge.

\begin{example}{(Nested tori)}\label{cabnestedex}
If $X=\{(y^3-x^4)(y^3-x^5)=0\}$ then there are two groups of weight one. The outer slope is $v=(3,4)$ and the inner slope is $v'=(3,5)$. Here $a=(1,1)$, $b=(2,3)$ and $a'=(1,2)$. The second row of Eqn. \eqref{cabtable} gives the first two moves. In the display below the left entry of each pair is on the outer torus.
$$
 ((3,4),(3,5))\ \longrightarrow\
 ((1,2),(3,5))\ \longrightarrow\
 (2,3)\ \longrightarrow\ (0,1).
$$
The last move uses the third row, and the meridian $(0,1)$ is capped. The linking number of the two curves in the middle is $2\cdot 3=6$. The Euler numbers of the three bands are $2-12=-10$, $-2\cdot 6=-12$ and $0-6=-6$, respectively. So $e=-28$ and $\gamma=2$. Equivalently,
$$B=12+15+2\cdot12=51,\qquad D=1+2=3 \conj{ and } \Phi=24.$$
The surface is connected with $b_1=3$, and $\Phi=14+12-2=24$ because the branches have linking number $12$.
\end{example}

\begin{example}{(Two branches with a common companion)}
Let $X=\{(y^2-x^3)((y-x^2)^2-x^3)=0\}$. The first stage has a single slope $(2,3)$ with weight two. In the coordinates $x=u^2$, $y=u^3(1+z)$ the child consists of $z=0$ and $z=u$. After a translation these are two parallel curves of class $(1,1)$, one in each of two adjacent solid tori. They cancel by an annulus. So the child contributes $4/2=2$ and has no output. The parent contributes $6\cdot 2^2/2=12$, and $\Phi=14$. After the insertion the annulus has framing $1+6=7$, in agreement with $\lk(K_1,K_2)=7$.
\end{example}

\begin{example}{(An iterated cable)}\label{cabcableex}
If $x=t^4$ and $y=t^6+t^7$ then the first slope is $(2,3)$ with weight two. The child is $u=t^2$, $z=t$, which has class $(2,1)$ in the product coordinates. So its class with respect to the Seifert framing of the trefoil is $(2,13)$. One pinch in the child gives $(0,1)$, which is capped. Its contribution is $(2-2)/2=0$ and there is no curve left on the companion. The parent contributes $6\cdot 2^2/2=12$. The surface is a M\"obius band with $e=-26$.
\end{example}

\begin{example}{(The surface for \S \ref{cabtreesec})}\label{cabmixcontex}
Let $X$ be the singularity of \S \ref{cabtreesec}. In the child $Y$ the two graphs $z=0$ and $z=u^2$ become parallel copies of $(1,2)$ after a translation. Their annular cancellation contributes $(8-0)/2=4$ to $\Phi$. So the root has exactly the movie of Ex. \ref{cabnestedex}, although its quadratic form uses all four branches. Combining the equal slopes in Eqn. \eqref{cabquadratic} gives
$$B=12\cdot 3^2+15+2\cdot 12\cdot 3=195 \conj{ and }
\Phi(\NX)=4+(195-3)/2=100.$$
There are two pinches and one final connecting tube.
\end{example}

\section{Ballinger's invariant and skein lasagna}\label{khsec}

In this section we show that when $X$ has one branch the number $S(X)$ is equal to the invariant $t(\LX)$ of W. Ballinger. We introduce conditions under which the corresponding class in Khovanov homology gives a label for singular points in the skein lasagna construction. Statements here depend on the results in the preprint \cite{Bal}.

\subsection{The invariant of Ballinger}\label{khinvsec}

We write $\Kh^{h,q}(L)$ for Khovanov homology \cite{Kh} in bidegree $(h,q)$, where $h$ is the homological grading and $q$ is the quantum grading, and $\Khr^{h,q}(L)$ for reduced Khovanov homology with basepoint on a marked component. 

Recall that in \cite{Bal} a link $L$ with a marked component is assigned a filtered complex $\bar C(L)$ of abelian groups with an internal grading $q-3h$ \cite[Thm. 5.1]{Bal}. The filtration grading is the homological grading $h$, $F^n \bar C(L)=\oplus_{h\geq n} \bar C^h$, and the $E_2$-page of the spectral sequence associated to this filtration is $\Khr(L)$. If $K$ is a knot then the homology of the total complex of $\bar C(K)$ is $\ZZ$ in internal grading $0$. If $k$ is a field then $t_k(K)$ is defined to be the largest $n$ in the filtration grading for which there is a cycle in $\bar C(K)\otimes k$ which generates the total homology and is a sum of homogeneous elements of filtration grading at least $n$ \cite[Def. 5.2]{Bal}. Equivalently,
\[ t_k(K) = \max \{ n : H(F^n\bar C(K)\otimes k)\to H(\bar C(K)\otimes k) \textnormal{ is onto} \}. \]
We use two properties of this invariant. 
\begin{enumerate}
\item If $K$ bounds a connected surface $F\subset B^4$, which may be non-orientable, then $\vnp{t_k(K) + e(F)/2}\leq b_1(F)$ \cite[Thm. 1.1]{Bal}. 
\item If $K_2$ is obtained from $K_1$ by a positive full twist on $n$ coherently oriented strands (see the paragraph before Lem. \ref{khtwistlem}) then $t_k(K_2)\leq t_k(K_1) + \floor{n^2/2}$ \cite[Lem. 6.4]{Bal}. 
\end{enumerate}
The proof of \cite[Lem. 6.4]{Bal} uses the fact that the Khovanov homology of $T(n,n)$ is supported in homological gradings $0\leq h\leq\floor{n^2/2}$; for even $n$ this is \cite[Thm. 1]{Sto}, for every $n$ see \cite[Thm. 2.1(1)]{Ren}. The normal Euler number in \cite{Bal} has the sign convention of Def. \ref{eulerdef}: the M\"{o}bius band bounded by $T(2,n)$ is a checkerboard surface of a diagram with $n$ positive crossings, and it has $e = -2n$ \cite[Lem. 6.2]{Bal}.

The next lemma builds $\LX$ from the unknot by full twists, one for each blow-up. Suppose that a knot $J$ meets a disk $D\subset S^3$ transversally in $n$ points with the same sign. The complement $V$ of a tubular neighborhood of $\pa D$ is an unknotted solid torus which contains $J$, and we say that a positive full twist of $V$ along $D$ changes $J$ by a {\em positive full twist on $n$ coherently oriented strands}. 

\begin{lemma}\label{khtwistlem}
If $X$ has one branch then $\LX$ is obtained from the unknot by a sequence of isotopies and positive full twists on coherently oriented strands, with one full twist on $m_P$ strands for each infinitely near point $P$ of $X$.
\end{lemma}
\begin{proof}
When $X$ has one branch the tree of \S\ref{cablinksec} is a chain which ends in an unknot. Consider a vertex with vector $(p,q)$ and weight $w$, and let $\hat\beta\subset S^1\times D^2$ be the closed braid of its child, which has $w$ strands. Let $\iota_{a,b}:S^1\times D^2\to S^3$ be the embedding onto a neighborhood of a curve of class $(a,b)$ on a torus $T$, with the framing of $T$. Then the link of the vertex is $\iota_{p,q}(\hat\beta)$ and the link of the child is $\iota_{1,0}(\hat\beta)$. The curves of class $(0,1)$ and $(1,0)$ on $T$ bound meridian disks on the two sides of $T$, and a curve of class $(a,b)$ meets them in $a$ and $b$ points. So the positive Dehn twists along these curves take $\iota_{a,b}$ to $\iota_{a,a+b}$ and $\iota_{a+b,b}$, and they are positive full twists on $wa$ and $wb$ coherently oriented strands of $\iota_{a,b}(\hat\beta)$, respectively. Starting with $(p,q)$, undo such twists by subtracting the smaller entry from the larger, until $(1,1)$ and then $(1,0)$ is reached. The twists were on $w\min(a,b)$ strands, and by the proof of Lem. \ref{cabvectorlem} these are the multiplicities at this vertex. Any other infinitely near points have multiplicity one, and a full twist on one strand does not change a knot.
\end{proof}

\begin{prop}\label{khknotprop}
If $X$ has one branch then $t_k(\LX) = S(X)$ for every field $k$. In particular, $\Khr^{S,3S}(\LX;k)\ne 0$ where $S = S(X)$.
\end{prop}
\begin{proof}
If $X$ is smooth then $\LX$ is the unknot and both sides are zero. Otherwise, by Lem. \ref{khtwistlem} and \cite[Lem. 6.4]{Bal}, applied to each full twist, $t_k(\LX)\leq\sum_P\floor{m_P^2/2} = S(X)$. For the reverse inequality, the surface $\NX$ of Thm. \ref{nxthm} is connected with boundary the knot $\LX$, and $-e(\NX)/2 - b_1(\NX) = \Phi(\NX) = S(X)$. So $t_k(\LX)\geq S(X)$ by \cite[Thm. 1.1]{Bal}.

For the last statement, a generator of the total homology of $\bar C(\LX)\otimes k$ gives a nonzero element of the $E_\infty$-page in filtration grading $t_k(\LX)$ and internal grading $0$. So the $E_2$-page is nonzero in the bidegree $(h,q)$ with $h = S$ and $q - 3h = 0$, see the proof of \cite[Prop. 6.1]{Bal}.
\end{proof}

For torus knots Prop. \ref{khknotprop} follows from the recurrence \cite[Prop. 6.3]{Bal}. The proof shows a little more. The generator of the total homology determines a nonzero element
$$z_X\in E_\infty^{S,3S}(\LX;k),$$
which is well-defined up to sign, since it is the image of a generator of the integral total homology, and the group $E_\infty^{S,3S}(\LX;k)$ is a subquotient of $\Khr^{S,3S}(\LX;k)$. For example, for the right-handed trefoil $z_X$ spans $\Khr^{2,6}(T(2,3);k)$.

\subsection{Labels for singular points}\label{khclasssec}

Our interest in these classes comes from the possibility of extending the skein lasagna modules of \cite{MWW} to surfaces with singular points of the kind studied here. Suppose that $X$ has one branch, let $k$ be a field and put $S=S(X)$. The complex $\bar C(\LX)$ is the quotient $C(\LX)/x$ of a filtered complex $C(\LX)$ with an action of a variable $x$ \cite[Def. 4.3]{Bal}, and $\hat C=C(\LX)/x^2$ has $E_2$-page $\Kh(\LX)$. Assume that
\begin{equation}\label{kheq}
\Khr^{S,3S}(\LX;k)\cong k,\qquad \Kh^{S,3S-1}(\LX;k)\cong k\conj{and}\Khr^{S,3S-2}(\LX;k)=0.
\end{equation}
The inclusion $x\hat C\subset\hat C$ induces an exact sequence
$$\Khr^{S,3S}(\LX;k)\to\Kh^{S,3S-1}(\LX;k)\to\Khr^{S,3S-2}(\LX;k)=0,$$
so by Eqn. \eqref{kheq} the first map is an isomorphism. Since $z_X\neq0$ and $E_\infty^{S,3S}(\LX;k)$ is a subquotient of the one-dimensional group $\Khr^{S,3S}(\LX;k)$, the class $z_X$ spans this group, and so we conclude that $xz_X$ spans $\Kh^{S,3S-1}(\LX;k)$. Moreover, this class is well-defined up to sign, because $z_X$ is, and moving the basepoint along the knot can change $x$ by a sign. So there is no obstruction to employing Ren's labelling mechanism \cite[\S3.2(3)]{CCKK} with the label $xz_X$ to obtain an extension of the skein lasagna construction, up to sign, to surfaces with singular points modelled on $X$. A calculation with \cite{khoca} shows that the hypotheses in Eqn. \eqref{kheq} hold for $k=\QQ$ and $k=\FF_2$ when $\LX$ is $T(2,q)$ with $q\le51$, $T(3,q)$ with $q\le40$, $T(4,5)$, $T(4,7)$ or $T(5,6)$. We will explore a more general mechanism for extension in a future paper.


\begin{thebibliography}{RSWWZ}

\bibitem[Bal]{Bal} W. Ballinger, {\em Concordance invariants from the $E(-1)$ spectral sequence on Khovanov homology}, arXiv:2004.10807.

\bibitem[Bat]{Bat} J. Batson, {\em Nonorientable slice genus can be arbitrarily large}, Math. Res. Lett., 21, 2014, no. 3, 423--436.

\bibitem[BT]{BT} M. Borodzik and M. Teragaito, {\em Hyperbolic L-space knots not concordant to algebraic knots}, Pacific J. Math., 335, 2025, no. 1, 33--51.

\bibitem[CCKK]{CCKK} S. Carter, B. Cooper, M. Khovanov and V. Krushkal, {\em An extension of Khovanov homology to immersed surface cobordisms}, arXiv:2510.14760.

\bibitem[Cav]{Cav} A. Cavallo, {\em Locally equivalent Floer complexes and unoriented link cobordisms}, Algebr. Geom. Topol., 24, 2024, no. 6, 3235--3290.

\bibitem[EN]{EN} D. Eisenbud and W. Neumann, {\em Three-dimensional link theory and invariants of plane curve singularities}, Ann. of Math. Stud., 110, Princeton Univ. Press, 1985.

\bibitem[FK]{FK} P. Feller and D. Krcatovich, {\em On cobordisms between knots, braid index, and the Upsilon-invariant}, Math. Ann., 369, 2017, no. 1-2, 301--329.

\bibitem[GL]{GL} C. McA. Gordon and R. A. Litherland, {\em On the signature of a link}, Invent. Math., 47, 1978, no. 1, 53--69.


\bibitem[JVC]{JVC} S. Jabuka and C. A. Van Cott, {\em On a nonorientable analogue of the Milnor conjecture}, Algebr. Geom. Topol., 21, 2021, 2571--2625.

\bibitem[Khoca]{khoca} L. Lewark, {\em khoca}, a knot homology calculator, \url{http://lewark.de/lukas/khoca.html}.

\bibitem[Kh]{Kh} M. Khovanov, {\em A categorification of the Jones polynomial}, Duke Math. J., 101, 2000, no. 3, 359--426.

\bibitem[KM]{KM} P. B. Kronheimer and T. S. Mrowka, {\em Gauge theory for embedded surfaces. I}, Topology, 32, 1993, no. 4, 773--826.

\bibitem[L\^{e}]{Le} L\^{e} D\~{u}ng Tr\'{a}ng, {\em Plane curve singularities and carousels}, Ann. Inst. Fourier (Grenoble), 53, 2003, no. 4, 1117--1139.

\bibitem[Lee]{Lee} E. S. Lee, {\em An endomorphism of the Khovanov invariant}, Adv. Math., 197, 2005, no. 2, 554--586.

\bibitem[LRS]{LRS} A. S. Levine, D. Ruberman and S. Strle, {\em Nonorientable surfaces in homology cobordisms}, with an appendix by I. M. Gessel, Geom. Topol., 19, 2015, no. 1, 439--494.

\bibitem[Lobb]{Lobb} A. Lobb, {\em A counterexample to Batson's conjecture}, Math. Res. Lett., 26, 2019, no. 6, 1789.

\bibitem[Mil]{Mil} J. Milnor, {\em Singular points of complex hypersurfaces}, Ann. of Math. Stud., 61, Princeton Univ. Press, 1968.

\bibitem[MWW]{MWW} S. Morrison, K. Walker and P. Wedrich, {\em Invariants of $4$-manifolds from Khovanov-Rozansky link homology}, Geom. Topol., 26, 2022, no. 8, 3367--3420.

\bibitem[OSS]{OSS} P. Ozsv\'{a}th, A. Stipsicz and Z. Szab\'{o}, {\em Unoriented knot Floer homology and the unoriented four-ball genus}, Int. Math. Res. Not. IMRN, 2017, no. 17, 5137--5181.

\bibitem[Ras]{Ras} J. Rasmussen, {\em Khovanov homology and the slice genus}, Invent. Math., 182, 2010, no. 2, 419--447.

\bibitem[Ren]{Ren} Q. Ren, {\em Lee filtration structure of torus links}, arXiv:2305.16089.

\bibitem[Sab]{Sab} J. M. Sabloff, {\em On a refinement of the non-orientable 4-genus of torus knots}, Proc. Amer. Math. Soc. Ser. B, 10, 2023, 242--251.

\bibitem[Sato]{Sato} K. Sato, {\em An unoriented analogue of slice-torus invariant}, arXiv:2404.04056.

\bibitem[Sto]{Sto} M. Sto\v{s}i\'{c}, {\em Khovanov homology of torus links}, Topology Appl., 156, 2009, no. 3, 533--541.

\bibitem[Tan]{Tan} M. Tange, {\em Upsilon invariants of L-space cable knots}, arXiv:1703.08828.

\bibitem[Wall]{Wall} C. T. C. Wall, {\em Singular points of plane curves}, London Math. Soc. Stud. Texts, 63, Cambridge Univ. Press, 2004.

\end{thebibliography}
\end{document}